\documentclass[11pt,reqno]{amsart}

\usepackage{amsmath,amsthm,amssymb,enumitem,xspace, calc}

\newcommand{\R}{\mathbb{R}}

\DeclareMathOperator{\cl}{cl}

\DeclareMathOperator*{\argmin}{arg\,min}

\DeclareMathOperator{\proj}{proj}

\DeclareMathOperator*{\Diag}{Diag}

\newcommand{\norm}[2]{\left\|#2\right\|_{#1}}

\newcommand{\bigO}[1]{\ensuremath{\mathcal{O}(#1 )}}

\newtheorem{proposition}{Proposition}
\newtheorem{theorem}{Theorem}
\newtheorem{corollary}{Corollary}
\newtheorem{lemma}{Lemma}
\theoremstyle{definition}
\newtheorem{definition}{Definition}
\newtheorem{example}{Example}
\theoremstyle{remark}

\DeclareMathOperator{\meet}{\wedge}
\DeclareMathOperator{\join}{\vee}
\DeclareMathOperator*{\bigmeet}{\bigwedge}
\DeclareMathOperator*{\bigjoin}{\bigvee}

\usepackage{algorithm,algorithmicx}
\usepackage{algpseudocode}
\usepackage{bbm}
\usepackage[mathlines,pagewise,left]{lineno}
\usepackage{amssymb}

\usepackage{color,xcolor,tikz}
\usetikzlibrary{arrows.meta,shapes.geometric,chains, calc, fit, backgrounds}  
\usepackage{amsmath}
\usepackage{bcol}
\usepackage{multirow, array}
\usepackage{arydshln}
\usepackage{caption}
\usepackage{xspace}
\usepackage[numbers]{natbib}
\usepackage{comment}
\usepackage[toc,page]{appendix}
\usepackage{graphicx} 
\usepackage{booktabs,stackengine} 
\usepackage{pdflscape}
\usepackage[export]{adjustbox}
\usepackage[font=scriptsize]{subfig}
\usepackage{mathtools}
\usepackage{hyperref}
\usepackage{bm}
\usepackage[normalem]{ulem}

\usepackage{amsthm}
\newtheorem*{examplecont}{Example~\ref*{ex:hull} (continued)}
\theoremstyle{definition}
\newtheorem{assumption}{Assumption}
\theoremstyle{remark}
\usepackage[framemethod=TikZ]{mdframed}

\DeclareMathOperator*{\one}{\textbf{1}}

\newcommand{\set}[1]{\ensuremath{\mathcal{#1}}}

\DeclareMathOperator{\lattHull}{\textsc{Latt}}
\newcommand{\pattern}{\ensuremath{p\xspace}}

\newcolumntype{\resetRow}{>{\global\let\currentrowstyle\relax}}
\newcolumntype{^}{>{\currentrowstyle}}

\def\SingleSpacedXI{\linespread{1.1}}
\SingleSpacedXI

\algrenewcommand\algorithmicrequire{\textbf{Input:}}
\algrenewcommand\algorithmicensure{\textbf{Output:}}
\algrenewcommand{\algorithmiccomment}[1]{\hfill$\triangleright$ #1}

\usepackage[colorinlistoftodos,prependcaption,textsize=small]{todonotes}

\title[A Polynomial Algorithm for Box-Constrained ZQP]{A Polynomial Algorithm for Box-Constrained Submodular Quadratic Minimization}
\author{Shaoning Han}
\thanks{ \noindent \hskip -5mm	
	S. Han: Department of Mathematics, and Institute of Operations Research and Analytics, National University of Singapore. Singapore 119076. \texttt{shaoninghan@nus.edu.sg}.
}
\begin{document}
\maketitle
\begin{abstract}
	We study the minimization of a quadratic submodular function over a box, which is generally neither convex nor concave. Submodular minimization over discrete domains has long been known to be polynomially solvable. However, in the continuous setting, whether even this quadratic case admits a polynomial algorithm has remained an open question. In this paper, we propose the first polynomial algorithm for the problem. The algorithm reduces the problem to a sequence of discrete submodular minimizations over nested lattices while progressively refining a convex approximation of the objective. It computes an $\epsilon$-optimal solution in time polynomial in the problem dimension and $\log(1/\epsilon)$. When the problem data are rational, it further yields an exact global optimal solution in polynomial time.
	\vskip 3mm
	\noindent  
	
	\vspace{1em}
\end{abstract}

\section{Introduction}\label{sec:intro}
In this paper, we consider the problem
\begin{equation}\label{eq:zqp}
	\begin{aligned}
		\min_{x\in\R^n}\;& f(x):=x^\top Q x + q^\top x\\
		\text{s.t. }& x\in[0,1]^n,
	\end{aligned}\tag{ZQP}
\end{equation}
where $q\in\R^n$ and $Q\in\R^{n\times n}$ is a symmetric \emph{Z-matrix}, that is, $Q_{ij}\le 0$ for all $i\neq j$. We denote by $f^*$ the optimal value of \eqref{eq:zqp}. Because any box feasible region $\Pi_{i=1}^n[\ell_i,u_i]$ can be transformed into $[0,1]^n$ by an affine change of variables without altering the Z-property, the bounds $0$ and $1$ are assumed without loss of generality. Note that the objective $f$ is in general neither convex nor concave due to the unrestricted diagonal entries of $Q$. 

The sign pattern of $Q$ endows \eqref{eq:zqp} with a lattice structure
and renders $f$ submodular. Specifically, a function
$g:\R^n\to\R$ is called \emph{submodular} if
\[
g(x\join y)+g(x\meet y)\le g(x)+g(y)
\qquad \text{for all } x,y\in\R^n,
\]
where $x\join y$ and $x\meet y$ denote the componentwise maximum and
minimum of $x$ and $y$, respectively. It is well known that a twice
continuously differentiable function is submodular if and only if its
Hessian is a Z matrix \cite{Topkis78}. Problem~\eqref{eq:zqp} is
therefore the quadratic case of continuous submodular minimization.

From a modeling perspective, submodularity captures the phenomenon of
\emph{diminishing returns} observed in many applications. In this setting,
increasing one variable does not raise the marginal cost of increasing
another. Direct applications of \eqref{eq:zqp} include the pricing of substitute products
under linear demand~\cite{denBoer14,BNW26}, network games with strategic
complementarities~\cite{BKD14}, and bilateral obstacle problems~\cite{KKT03}. Problems of this form
also arise in moment-based distributionally robust optimization and in the
computation of covariance bounds for bounded random variables~\cite{BNW26}.
For further applications of general continuous submodular optimization, we refer
the reader to~\cite{Bach19,Bian17,SJ17}. Quadratic programs with
Z-matrices have long been studied in connection with linear
complementarity problems~\cite{Chandra70,CPS}. More recently, such
quadratic programs have attracted interest in modern machine learning and data
science applications~\cite{atamturk2021sparse,HHGCP24}.

Without the sign condition on $Q$, box-constrained quadratic programs are fundamentally NP-hard and can be hard even to approximate \cite{deKlerk08,Hastad01}. In practice, such nonconvex quadratic programs are typically tackled using either classical nonlinear programming methods \cite{CL96, MR15, ChenLu26, HTP22} or general-purpose global optimization methods such as branch and bound \cite{BL09,VN05, HMP12}. The
former are often fast but can only deliver a stationary solution with no global optimality guarantee. The latter are able to
find a global optimal solution, but they often lack favorable complexity bounds and can perform poorly in worst case scenarios. In this paper, we aim to develop a polynomial algorithm for solving \eqref{eq:zqp} to global optimality.

\subsection{Related literature}
Two extreme cases of \eqref{eq:zqp} are well understood. First, if $Q$ is positive semidefinite, then \eqref{eq:zqp} is a convex quadratic program and can be solved in polynomial time \cite{KTK80}. In fact, since $Q$ is a Z-matrix, the problem can be even solved in strongly polynomial time $\bigO{n^3}$ by parametric principle pivoting \cite{PH23}. Second, if the diagonal entries of $Q$ are nonpositive, then \eqref{eq:zqp} admits a binary optimal solution and can therefore be solved as either a minimum cut problem \cite{PR75} or a linear optimization problem \cite{Padberg89}. In this case, the objective function is \emph{DR-submodular} \cite{yu2024constrained, HKMS20, GSS25}, which also subsumes the concave case $Q\preceq 0$. Notably, the two cases are tractable for different reasons, namely convexity in the former and submodularity in the latter. Neither argument alone applies when $Q$ is indefinite and has positive diagonal entries.

 More tractable cases of \eqref{eq:zqp} are studied in literature under restrictions on the linear term $q$, the dimension $n$, or the sparsity pattern of $Q$. Building on the work of \citet{Zhang00}, \citet{KK03}
 show that the standard semidefinite relaxation solves \eqref{eq:zqp} if
 $q\le 0$. More recently, \citet{BNW26} propose a stronger semidefinite
 relaxation that incorporates RLT inequalities and prove that it is exact
 for $n\le 3$.  They also provide an instance with $n=4$ where a positive gap persists for the proposed relaxation; see also \cite{ZW26} for further analysis. Finally, \citet{DPK26} show that when the sparsity pattern of $Q$ forms a forest, a box-constrained quadratic program can be solved in strongly polynomial
 time by dynamic programming, even without the sign condition on $Q$. In fact, any such problem can be written in the form
 \eqref{eq:zqp} by replacing properly selected variables $x_i$ with $1-x_i$.
 
 Since \eqref{eq:zqp} has a submodular objective, generic continuous submodular minimization algorithms are applicable. \citet{Bach18, Bach19}
  develops algorithms based on discretization for computing an $\epsilon$-approximate solution to a Lipschitz submodular minimization problem over a box. \citet{ALS20} further refine this approach using randomization techniques, improving the dependence on the dimension from cubic to nearly linear. However, the complexity bounds for all these algorithms grow polynomially with $1/\epsilon$ instead of $\log(1/\epsilon)$. In other words, their running time depends exponentially on the number of bits of accuracy. Whether \eqref{eq:zqp} can be solved in polynomial time is explicitly posed as an open question in \cite{BNW26}. To the best of our knowledge, no polynomial algorithm for \eqref{eq:zqp} is known.
 
%
 \subsection{Contributions and outline}
 In this paper, we propose an algorithm that computes an $\epsilon$-optimal
 solution in time polynomial in $n$ and $\log(1/\epsilon)$ (i.e., the number of the bits of solution accuracy). Here, a solution
 $x\in[0,1]^n$ is called $\epsilon$-optimal if it satisfies
 $f(x)\le f^*+ \epsilon\norm{\infty}{Q}$. For rational data, a standard
 routine can convert a sufficiently accurate approximate solution into an
 exact global optimal solution of \eqref{eq:zqp}. Since only polynomially
 many bits of accuracy are needed for the conversion, our algorithm is able to deliver the exact solution of \eqref{eq:zqp} in polynomial time. 
 
 The proposed algorithm solves \eqref{eq:zqp} by minimizing a sequence of discrete submodular functions $v_k(\cdot)$ over nested distributive lattices $\Psi_k$. Roughly speaking, the algorithm first divides the feasible region $[0,1]^n$ into a manageable number of small subboxes. Each $\Psi_k$ correspond to a family of subboxes of $[0,1]^n$. For a given element of \(\Psi_k\), the value of \(v_k\) can be computed by solving a convex approximation of (ZQP) over the corresponding subbox. At each iteration, the algorithm minimizes $v_k$ over $\Psi_k$ to obtain an $\epsilon_k$-optimal solution of \eqref{eq:zqp}. Based on the result, we discard some subboxes from $\Psi_k$ that are impossible to contain good enough solutions of \eqref{eq:zqp}. The remaining subboxes form the lattice $\Psi_{k+1}$ for next iteration, in which we refine the convex approximation to obtain $v_{k+1}$. Minimizing $v_{k+1}$ over $\Psi_{k+1}$ can in turn  improve the solution accuracy $\epsilon_k$ by a constant factor. We repeat this process until the solution attains the required accuracy.
 
 In total, the algorithm solves $\bigO{n^{7/2}\log^3(n/\epsilon)}$ discrete submodular minimization problems which translate into $\bigO{n^{29/2}\log^8(n/\epsilon)}$ arithmetic operations in the worst case. While the overall complexity looks daunting, the situation is similar to that of the ellipsoid method, which gave the first polynomial algorithm for linear programming but was less practical than the simplex methods then in use. The ellipsoid method later became a powerful tool for establishing the polynomial solvability of combinatorial optimization problems; see the monograph \cite{grotschel1988geometric}. As the first polynomial algorithm for solving \eqref{eq:zqp}, our approach similarly serves as a starting point for developing more efficient polynomial algorithms for \eqref{eq:zqp} and for more general continuous submodular minimization problems.
 

The remainder of the paper is organized as follows. In Section~\ref{sec:preliminary}, we review the necessary background on submodular functions and lattice hulls and discuss the roles of convexity and submodularity in solving \eqref{eq:zqp}.  Section~\ref{sec:algorithm} is devoted to the description of the algorithm. We specify the key parameters of our algorithm in Section~\ref{sec:analysis-one} and prove its correctness. In Section~\ref{sec:impl}, we discuss implementation details of the subroutines and analyze the complexity of the algorithm. 

\subsection{Notation} For positive integer $n$, we let $[n]:=\{1,2,\dots,n\}$. We denote by $\one$ the vector of all ones and $I$ the identity matrix, whose dimensions are clear from the context.  Given $x\in\R^n$ and $\alpha\subseteq[n]$, $x_{\alpha}\in\R^{\alpha}$ is the subvector indexed by $\alpha$. We also denote by $\alpha^c=[n]\setminus\alpha$ the complement of $\alpha$. Similarly, given $\alpha,\beta\subseteq[n]$, $Q_{\alpha\beta}$ is the submatrix of $Q$ with rows indexed by $\alpha$ and columns indexed by $\beta$. Moreover, we use $\Diag\left[(v_i)_{i\in\alpha}\right]\in\R^{\alpha\times\alpha}$ to denote the diagonal matrix with diagonal entries $v_i$, $i\in\alpha$. Following this notation,  $\Diag\left[(v_i)_{i\in\alpha}\right]^{-2}$ has diagonal entries $v_i^{-2}$. For $x,y\in\R^n$, we say that $y$ \emph{dominates} $x$ if $x\le y$.

Problem~\eqref{eq:zqp} and the notion of $\epsilon$-optimality are invariant under positive scaling of $f$. For this reason, we impose the following normalization, which is assumed throughout the paper unless otherwise stated. 

\begin{assumption}\label{ass:normalization}
	The matrix satisfies $\displaystyle \norm{\infty}{Q}:=\max_{i\in[n]}\sum_{j\in[n]}|Q_{ij}|=1$.
\end{assumption}
Under Assumption~\ref{ass:normalization}, a point $x\in[0,1]^n$ is $\epsilon$-optimal if $f(x)\le f^*+\epsilon$. Moreover, since $|d_id_j|\le \frac{1}{2}\left( d_i^2+d_j^2 \right)$, for all $\alpha\subseteq[n]$ and $d\in\R^{\alpha}$ we have 
\begin{equation}\label{eq:normalization}
	\left| d^\top Q_{\alpha\alpha} d \right| \le \sum_{i\in\alpha} \sum_{j\in\alpha}|Q_{ij}|\frac{d_i^2+d_j^2}{2}\le d^\top d. 
\end{equation}
In particular, $|f(x)|\le n+\norm{1}{q}$ for all $x\in[0,1]^n$.

\section{Preliminary}\label{sec:preliminary}
In this section, we review the results on submodular functions and lattice hulls that are used in the paper. We then offer some important insights and considerations for algorithm design by examining how convexity and submodularity interact in a special case.
\subsection{Submodular functions and lattice hull}
We recall some basic notions in submodular optimization and lattice theory and refer to \cite{TopkisBook} for a systematic treatment. A set $\set{S}\subseteq\R^N$ is called a \emph{lattice} if $x\join y\in\set{S}$ and  $x\meet y\in\set{S}$ for all $x,y\in\set{S}$. Clearly, a Cartesian product of subsets of $\R$ is a lattice, and the intersection of lattices remains a lattice. In particular, a product of $k$ finite subsets of $\R$ is called a \emph{product of $k$ chains} and is a lattice.
\begin{definition}\label{def:submodular-function}
	Let $\set{S}\subseteq\R^N$ be a lattice. A function $g:\set{S}\to\R$ is submodular if $g(x\join y)+g(x\meet y)\le g(x)+g(y)$ for all $x,y\in\set{S}$.
\end{definition}
Observe that a separable function of the form $\sum_{i\in[N]}\psi_i(x_i)$ satisfies the inequality in Definition~\ref{def:submodular-function} with equality. Moreover, the sum of a submodular function and a separable function is submodular. We formally state the submodularity of the objective in \eqref{eq:zqp}.
\begin{proposition}[\cite{Topkis78}]
	The function $f(x)=x^\top Qx+q^\top x$ is submodular on $\R^n$ if and only if $Q$ is a Z-matrix. 
\end{proposition}

Binary submodular functions can also be defined through set functions. Given a finite ground set $E$, a set function $G:2^E\to\R$ is called submodular if $G(A\cup B)+G(A\cap B)\le G(A)+G(B)$ for all $A,B\subseteq E$. For each subset $A\subseteq E$, define the \emph{incidence vector} $\one_A$ as $(\one_A)_i=1$ if $i\in A$ and 0 otherwise.  Due to $\one_{A\cup B}=\one_A\join \one_{B}$ and $\one_{A\cap B}=\one_{A}\meet\one_B$ for all $A,B\subseteq E$, by identifying the subsets of $E$ with their incidence vectors, the set submodular function can be treated as the special case of Definition~\ref{def:submodular-function}. Binary (or set) submodular minimization (BSM for short) is the problem of minimizing such a function $G$ given by an evaluation oracle, that is, by a procedure that returns $G(A)$ for any given $A\subseteq E$. BSM can be solved in polynomial time. As far as we know, the best complexity of BSM is given by \cite{EN26}, which solves BSM with $\bigO{|E|^2\log(|E|)}$ oracle calls and $\bigO{|E|^4\log^{\bigO{1}}(|E|)}$ additional arithmetic operations. We refer the reader to 	\cite{Fujishige05,SchrijverBook} for more background.

Our approach rests on the following result which states that submodularity is preserved under partial minimization.
\begin{proposition}\cite[Theorem~2.7.6]{TopkisBook}\label{prop:marginal-topkis}
	Assume  $g:\set{S}\to\R$ is a  submodular function, where $\set{S}\subseteq\R^{N_1}\times\R^{N_2}$ is a lattice. If 
	\[ h(y):=\min\{ g(x,y):\;(x,y)\in\set{S} \}>-\infty,\quad\forall y\in\proj_y(\set{S}), \]
	then $h:\proj_y(\set{S})\to\R$ is submodular over the lattice $\proj_y(\set{S})$. 
\end{proposition}
Next, we recall the notion of a lattice hull.
\begin{definition}
	Given $\set{S}\subseteq\R^N$, the lattice hull of $\set{S}$ is defined as the smallest lattice containing $\set{S}$ in $\R^N$, which is denoted by $\lattHull(\set{S})$.
\end{definition}
Equivalently, in analogy with the convex hull, $\lattHull(\set{S})$ consists of points that are obtained from finitely many elements of $\set{S}$ by joins and meets. The following characterization of $\lattHull(\set{S})$ is collected from \cite{Veinott89,QT08}. We give a direct proof in the appendix.
\begin{proposition}\label{prop:caratheodory}
	Given a set $\set{S}\subseteq\R^n$ and a point $p\in\R^n$,  the following statements are equivalent:
	\begin{enumerate}[label=\textup{(\alph*)},nosep,leftmargin=*]
		\item $p\in\lattHull(\set{S})$;
		\item for every pair $(i,\ell)\in[n]\times[n]$, there exists $s\in\set{S}$ such that $s_i\ge p_i$ and $s_{\ell}\le p_{\ell}$;
		\item there exists $s^{i\ell}\in\set{S}$ for all $i,\ell\in[n]$ such that $p=\bigjoin_{i\in[n]}\bigmeet_{\ell\in[n]}s^{i\ell}$.
	\end{enumerate}
\end{proposition}
In particular, Proposition~\ref{prop:caratheodory}~(c) serves as the counterpart of Caratheodory Theorem in the lattice theory \cite{QT17}.  We now present an example to illustrate the characterization of lattice hull.
\begin{example}\label{ex:hull}
	Let $n=2$ and $\set{S}=\left\{ (1,2),(2,4),(3,1)\right\}$ (see Figure~\ref{fig:hull}). By Proposition~\ref{prop:caratheodory}, $\lattHull(\set{S})=\left(\{1,2,3\}\times\{1,2,4\}\right)\setminus\{(1,4)\}$. For instance, $(2,2)=((2,4)\meet (3,1))\join (1,2)\in\lattHull(\set{S})$, whereas $(1,4)\notin\lattHull(\set{S})$ since no $s\in\set{S}$ satisfies $s_2\ge 4$ and $s_1\le 1$.
\end{example}
\begin{figure}[H]
	\centering
	\begin{tikzpicture}[scale=0.8]
		\draw[->] (-0.5,0)--(4.8,0) node[right] {$x_1$};
		\draw[->] (0,-0.5)--(0,4.8) node[above] {$x_2$};
		\foreach \i in {1,...,4}{
			\node[below] at (\i,-0.12) {\small $\i$};
			\node[left] at (-0.12,\i) {\small $\i$};}
		\node[below left] at (-0.05,-0.05) {\small $0$};
		\foreach \i in {0,...,4}{\foreach \j in {0,...,4}{
				\fill[gray!55] (\i,\j) circle (1.3pt);}}
		\draw[densely dashed,gray] (2,4)--(2,1)--(3,1);
		\draw[densely dashed,gray] (1,2)--(2,2);
		\foreach \p in {(1,1),(2,1),(2,2),(3,2),(3,4)}{
			\draw[thick,fill=white] \p circle (3.4pt);}
		\foreach \p in {(1,2),(2,4),(3,1)}{
			\fill \p circle (3.4pt);}
	\end{tikzpicture}
	\caption{The set $\set{S}$ of Example~\ref{ex:hull} (filled circles) and the remaining elements of its lattice hull $\lattHull(\set{S})$ (open
		circles). The dashed lines indicate how $(2,2)$ is obtained: $(2,1)=(2,4)\meet(3,1)$ and
		$(2,2)=(2,1)\join(1,2)$.}
	\label{fig:hull}
\end{figure}
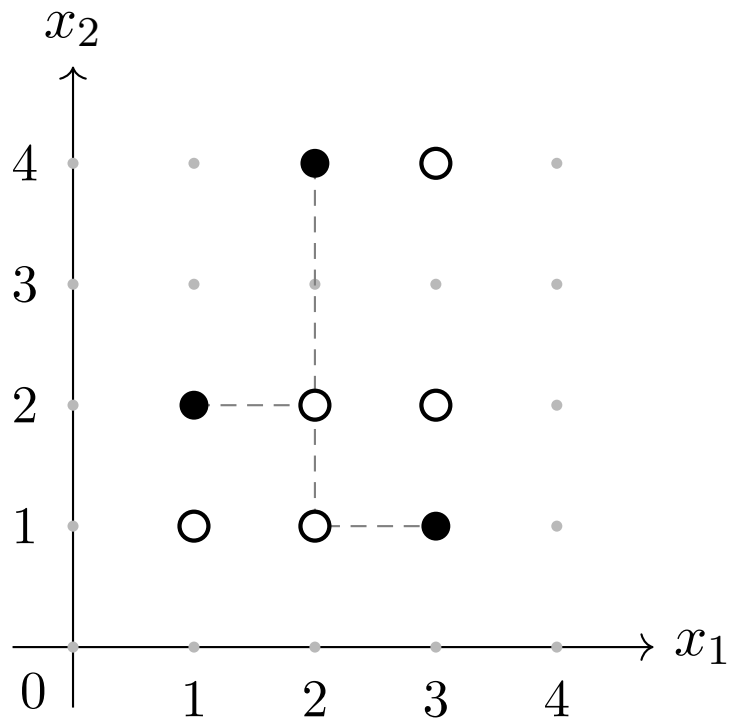
\begin{corollary}\label{cor:error-lattice-hull}
	Assume $g:\set{C}\to\R_+$ is a nonnegative submodular function, where $\set{C}$ is a product of $n$ chains. Then for any nonempty $\set{S}\subseteq \set{C}$,
	\[
	g(p)\le n^2\,\max_{s\in\set{S}}\,g(s)\qquad\forall p\in\lattHull(\set{S}).
	\]
\end{corollary}
\begin{proof}
	For $x,x'\in\set{C}$, submodularity and nonnegativity of $g$ imply $g(x\join x')\le g(x)+g(x')$ and
	$g(x\meet x')\le g(x)+g(x')$, which can be extended to the meet and join of finitely many elements by induction. Let $p\in\lattHull(\set{S})$. By Proposition~\ref{prop:caratheodory}, there exist
	$s^{i\ell}\in\set{S}$, $i,\ell\in[n]$, such that $p=\bigjoin_{i\in[n]}\bigmeet_{\ell\in[n]}s^{i\ell}$. Therefore,
	\begin{align*}
		g(p) =& g\left( \bigjoin_{i\in[n]}\bigmeet_{\ell\in[n]}s^{i\ell}\right)
		 \le\sum_{i\in[n]}g\left(\bigmeet_{\ell\in[n]}s^{i\ell}\right)
		 \le& \sum_{i\in[n]}\sum_{\ell\in[n]}g(s^{i\ell}) \le n^2\max_{s\in\set{S}}g(s).
	\end{align*}
\end{proof} 
Finally, we define the closure of $x\in\R^{N}$ in a finite lattice $\set{S}$ as 
\[ \cl(x;\set{S}):= \bigmeet\left\{ y\in\set{S}: y\ge x \right\}, \]
where for the empty set, we adopt the convention that $(\meet\emptyset)_i =\infty,\forall i\in[N]$. In other words, $\cl(x;\set{S})$ is the least element in $\set{S}$ that dominates $x$.
\subsection{Convexity versus submodularity}
In this section, we begin with a special case of \eqref{eq:zqp} and demonstrate some important considerations in algorithmic development. 

Consider the case of \eqref{eq:zqp} in which there exists a set $\alpha\subseteq[n]$ such that 
\begin{equation}\label{eq:special-case}
	Q_{\alpha\alpha}\succeq 0 \quad \text{ and }\quad Q_{ii}\le 0\;\forall i\notin \alpha.
\end{equation}
Note that this case covers the two extreme cases discussed in Section~\ref{sec:intro}: if $\alpha=[n]$, then \eqref{eq:zqp} is a convex program, whereas if $\alpha=\emptyset$, then \eqref{eq:zqp} is concave in each coordinate. For each $z\in\{0,1\}^{\alpha^c}$, define 
\begin{equation}\label{eq:special-case-value}
	v(z)=\min\{ f(x):\,x_{\alpha^c}=z,\;x_\alpha\in[0,1]^\alpha\}.
\end{equation}
\begin{proposition}\label{prop:special-case}
	Assume \eqref{eq:special-case} holds for \eqref{eq:zqp}. Then 
	\begin{enumerate}[label=\textup{(\alph*)},nosep,leftmargin=*]
		\item Function $v(\cdot)$ defined in \eqref{eq:special-case-value} is a submodular function over $\{0,1\}^{\alpha^c}$.
		\item  \eqref{eq:zqp} is equivalent to $\displaystyle\min_{z\in\{0,1\}^{\alpha^c}} v(z)$ and polynomially solvable. 
	\end{enumerate}
\end{proposition}
\begin{proof}
	Because $Q_{ii}\le 0$ for all $i\in\alpha^c$, there exists an optimal solution $x^*$ to \eqref{eq:zqp} such that $\displaystyle x_{\alpha^c}^*\in\{0,1\}^{\alpha^c}$, which proves the equivalence of \eqref{eq:zqp} and $\min\{v(z):\,z\in\{0,1\}^{\alpha^c}\}$. Because $Q_{\alpha\alpha}\succeq 0$, each $v(z)$ can be evaluated by solving a convex quadratic program~\eqref{eq:special-case-value} in polynomial time.  Moreover, Proposition~\ref{prop:marginal-topkis} implies that $v$ is a binary submodular function and thus can be minimized in polynomial time.
\end{proof}

The analysis of Proposition~\ref{prop:special-case} shows how the two arguments that settle the two extreme cases are combined: submodularity takes care of the variables at the boundary, and convexity the remaining ones. In general, the variables that are fixed at the boundary are not known in advance. A natural attempt is to introduce a vector $\pattern\in\{0,1,2\}^n$ to indicate for each $i\in[n]$, whether $x_i$ is fixed at 0 ($\pattern_i=0$), free in $[0,1]$ ($\pattern_i=1$), or fixed at 1 ($\pattern_i=2$). For each possible pattern $\pattern$, one can similarly define $v(\pattern)$ to be the minimum of $f$ over the face of $[0,1]^n$ described by $\pattern$, which turns out to be submodular over $\{0,1,2\}^n$; see Proposition~\ref{prop:bilivel-reformulation} in Section~\ref{sec:algorithm}. While the original \eqref{eq:zqp} is equivalent to a discrete submodular minimization problem $\min\left\{v(\pattern):\pattern\in\{0,1,2\}^n\right\}$ by construction, the issue is that evaluating $v(\pattern)$ amounts to solving a nonconvex quadratic program with a Z-matrix and is generally as difficult as solving the original \eqref{eq:zqp}.

To make $v(\pattern)$ computable, one may consider restricting $v$ to those $\pattern$ whose function value is defined by a convex quadratic program. More specifically, let $\alpha_\pattern=\{i\in[n]:\pattern_i=1  \}$ and define $\tilde\Omega=\{ \pattern\in\{0,1,2\}^n:\, Q_{\alpha_\pattern\alpha_\pattern}\succeq 0 \}$. It follows from second order optimality conditions that \eqref{eq:zqp} is equivalent to $\min\{ v(\pattern):\pattern\in\tilde\Omega \}$. Unfortunately, $\tilde\Omega$ is generally not a lattice of $\{0,1,2\}^n$ as shown in the following example.
\begin{example}
	Consider $Q=\begin{bmatrix}
		1&-2\\ -2&1
	\end{bmatrix}.$ Then since $Q_{11},Q_{22}\ge0$, one has  $\pattern^1=(1,2),\pattern^2=(2,1)\in\tilde\Omega$. However, $\pattern^1\meet\pattern^2=(1,1)\notin\tilde\Omega$ since $Q\not\succeq 0$.
\end{example}
In the next section, we show how to resolve the conflict between convexity and lattice structure by a more refined pattern notion and advanced convexification techniques.

\section{A sequential submodular minimization algorithm}\label{sec:algorithm}
In this section, we present a sequential submodular minimization algorithm for solving \eqref{eq:zqp}. The main ideas are summarized as follows.
\begin{enumerate}[label=\textup{(\alph*)},nosep,leftmargin=*]
	\item \emph{Two-layer submodular reformulation}. We divide the range $[0,1]$ of each variable into several small intervals, which results in a partition of $[0,1]^n$ into subboxes. Then we can rewrite \eqref{eq:zqp} as a two-layer submodular minimization. The outer problem is a discrete problem that selects a subbox, whereas the inner problem optimize the continuous variables over that subbox.
	\item \emph{Convex approximation.} The objective value of the discrete outer minimization problem is the minimum of $f$ over a box. To be able to compute it, we replace $f$ on each subbox by an approximation that is convex if the subbox is sufficiently small. The approximation quality is governed by a parameter $\lambda$.
	\item \emph{Sequential discrete submodular minimization over nested sublattices.} For the small values of $\lambda$ required by the accuracy, the approximation is not convex over all subboxes. We therefore solve the discrete problem only over a sublattice that contains a sufficiently good solution and on which all the problems are convex. Such sublattices are constructed sequentially by decreasing $\lambda$. After solving the discrete outer problem for the current value of $\lambda$, we keep the lattice hull of its nearly optimal solutions, discard other elements, and pass to the next smaller value.
\end{enumerate}
For ease of exposition, we present the algorithm in its generic form with key parameters to be specified in subsequent sections.
\subsection{A two-layer submodular reformulation}
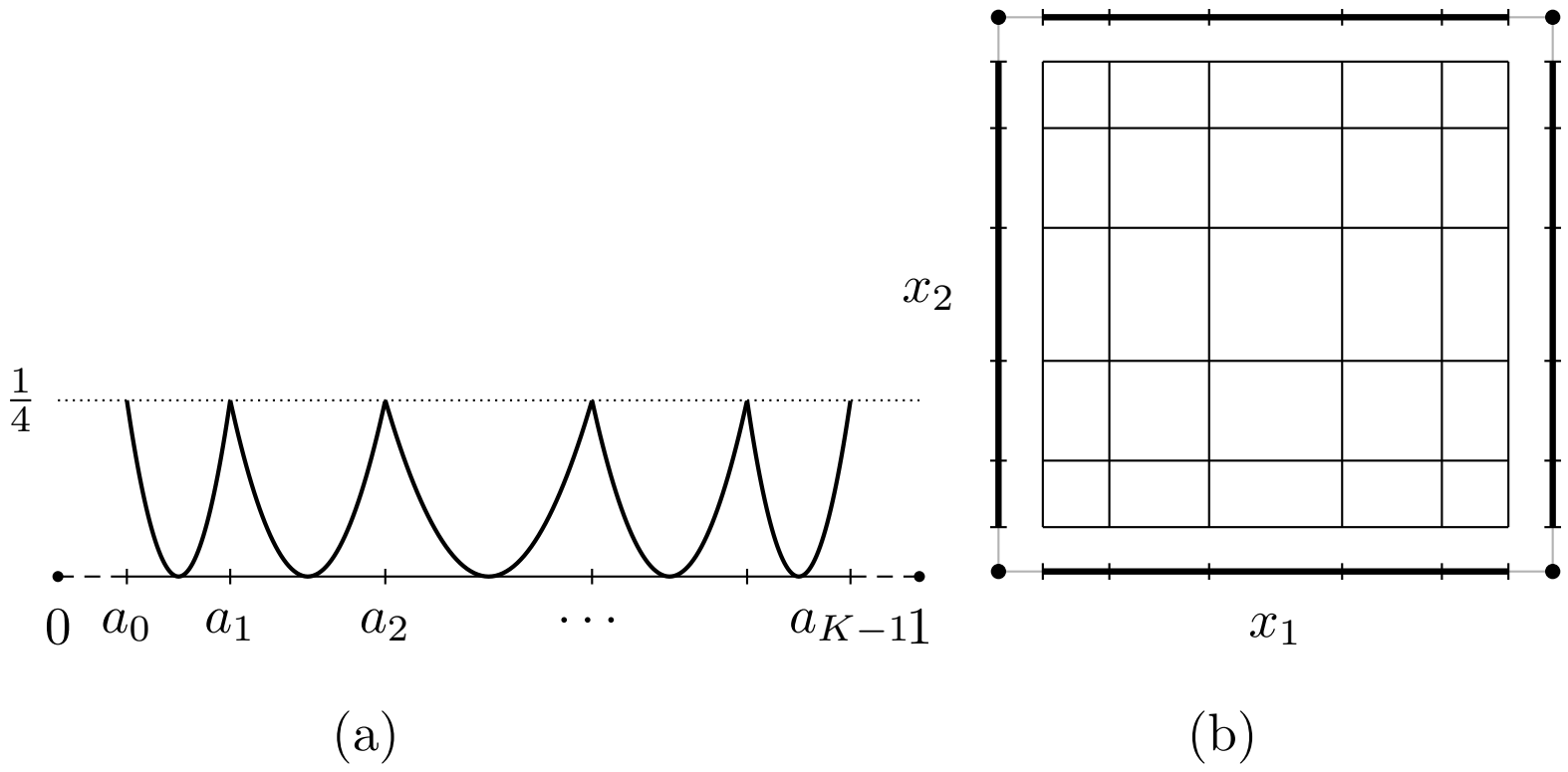
\begin{figure}[t]
	\centering
	\begin{minipage}[b]{0.40\textwidth}\centering
		\begin{tikzpicture}[x=8.8cm,y=7.2cm, scale=0.65]
			\draw[densely dotted] (0,0.25)--(1,0.25);
			\node[left] at (0,0.25) {\small $\frac14$};
			\draw[densely dashed] (0,0)--(0.08,0);
			\draw[densely dashed] (0.92,0)--(1,0);
			\draw (0.08,0)--(0.92,0);
			\foreach \a/\b in {0.08/0.2,0.2/0.38,0.38/0.62,0.62/0.8,0.8/0.92}{
				\pgfmathsetmacro{\c}{(\a+\b)/2}
				\pgfmathsetmacro{\w}{\b-\a}
				\draw[thick,domain=\a:\b,samples=30,smooth] plot (\x,{((\x-\c)/\w)^2});
				\draw (\a,-0.011)--(\a,0.011);}
			\draw (0.92,-0.011)--(0.92,0.011);
			\fill (0,0) circle (1.6pt);
			\fill (1,0) circle (1.6pt);
			\node[below] at (0,-0.018) {\small $0$};
			\node[below] at (1,-0.018) {\small $1$};
			\node[below] at (0.08,-0.018) {\small $a_0$};
			\node[below] at (0.2,-0.018) {\small $a_1$};
			\node[below] at (0.38,-0.018) {\small $a_2$};
			\node[below] at (0.62,-0.018) {\small $\cdots$};
			\node[below] at (0.92,-0.018) {\small $a_{K-1}$};
		\end{tikzpicture}\\[2pt]
		{\small (a)}
	\end{minipage}\hspace{0.5cm}
	\begin{minipage}[b]{0.4\textwidth}\centering
		\begin{tikzpicture}[x=4.6cm,y=4.6cm,scale=0.8]
			\draw[gray!60] (0,0) rectangle (1,1);
			\foreach \t in {0.08,0.2,0.38,0.62,0.8,0.92}{
				\draw (\t,0.08)--(\t,0.92);
				\draw (0.08,\t)--(0.92,\t);}
			\foreach \e in {0,1}{
				\draw[very thick] (0.08,\e)--(0.92,\e);
				\draw[very thick] (\e,0.08)--(\e,0.92);
				\foreach \t in {0.08,0.2,0.38,0.62,0.8,0.92}{
					\draw (\t,\e-0.015)--(\t,\e+0.015);
					\draw (\e-0.015,\t)--(\e+0.015,\t);}}
			\foreach \p in {(0,0),(1,0),(0,1),(1,1)}{\fill \p circle (1.8pt);}
			\node[below] at (0.5,-0.04) {\small $x_1$};
			\node[left] at (-0.04,0.5) {\small $x_2$};
		\end{tikzpicture}\\[2pt]
		{\small (b)}
	\end{minipage}
	\caption{(a) The intervals $I_0,\dots,I_K$ for $K=6$ and the graph of the function $\phi$ defined in Section~\ref{sec:convex-approximation}. (b) The set
		$\set{X}$ and its subboxes for $n=2$: rectangles in the interior, segments on the edges, and the four vertices of the box.}
	\label{fig:subboxes}
\end{figure}

Given $K$ breakpoints $0<a_0<a_1<\dots< a_{K-1}<1$, we consider the induced $K+1$ intervals
\[ I_0:=\{0\},\quad I_k:=[a_{k-1},a_k] \text{ for }k\in[K-1],\quad I_K:=\{1\}, \] 
where the first and last intervals are degenerate. For $k\in[K-1]$, we denote by $w_k=a_{k}-a_{k-1}$ and $\bar{a}_k=\frac{1}{2}(a_{k-1}+a_k)$ the width and the midpoint of $I_k$. 
Define $\Omega:=\left\{ 0,1,\dots,K \right\}^n$ which is a product of $n$ chains. Then each $\pattern=(\pattern_1,\dots,\pattern_n)\in\Omega$ selects one interval per variable and therefore defines the subbox $\set{B}(\pattern):= I_{\pattern_1}\times\dots\times I_{\pattern_{n}}$. The union of all subboxes gives the set
\[ \set{X}:=\bigcup_{\pattern\in\Omega}\set{B}(\pattern)=X^n, \]
where $X:=\{0\}\cup[a_0,a_{K-1}]\cup\{1\}$; see Figure~\ref{fig:subboxes} for illustration.

 In the constructed partition, we keep bounds $0$ and $1$ as intervals of their own, because deciding which variables are fixed at which bound is the combinatorial part of the problem. Also, the points with a coordinate in $(0,a_0)$ or $(a_{K-1},1)$ do not belong to any subbox. The reason for not covering these points will become clear in Section~\ref{sec:analysis-one}, where we show that the difference is negligible when $a_0$ and $1-a_{K-1}$ are small.  
With the notation introduced above, we have the following proposition.

\begin{proposition}\label{prop:bilivel-reformulation}
	Assume $g:\set{X}\to \R$ is a continuous submodular function. Then
	\begin{equation}\label{eq:bilevel-reformulation}
		\min_{x\in\set{X}} g(x)=\min_{\pattern\in\Omega}\min_{x\in\set{B}(\pattern)}g(x).
	\end{equation}
	Moreover, the value function 
	\[ v(\pattern)=\min_{x\in\set{B}(\pattern)}g(x)\]
	is submodular over $\Omega$.
\end{proposition}
\begin{proof}
	The right hand side of \eqref{eq:bilevel-reformulation} means first selecting a subbox then minimizing $x$ over that subbox. Therefore, \eqref{eq:bilevel-reformulation} holds trivially by construction. It remains to prove the submodularity of $v(\cdot)$. Consider the set $\set{S}=\left\{ (x,\pattern)\in\R^n\times\Omega:\,x\in\set{B}(\pattern) \right\}$. To prove $\set{S}$ is a lattice, we take $(x,\pattern),(x',\pattern')\in\set{S}$ and $i\in[n]$. If $\pattern_i<\pattern_i'$, then $x_i\le x_i'$ by construction, implying $\min\{ x_i,x_i'\}=x_i$ and $\max\{ x_i,x_i'\}=x_{i}'$. In this case,
	\begin{equation}\label{eq:verify-lattice}
	x_i\meet x_i'\in I_{\pattern_i\meet \pattern_i'}\text{ and }x_i\join x_i'\in I_{\pattern_i\join \pattern_i'}.
	\end{equation} Symmetrically, one can verify \eqref{eq:verify-lattice} for the case $\pattern_i>\pattern_i'$. If $\pattern_i=\pattern_i'$, it is obvious that \eqref{eq:verify-lattice} also holds. Consequently, by the definition of $\set{B}(\pattern)$, one has $(x\meet x',\pattern\meet \pattern')\in\set{S}$ and $(x\join x',\pattern\join \pattern')\in\set{S}$. This proves $\set{S}$ is indeed a lattice. Because $\proj_{\pattern}\set{S}=\Omega$, by Proposition~\ref{prop:marginal-topkis}, the marginal function $v(\pattern)=\min\{g(x):(x,\pattern)\in\set{S} \}$ is submodular.
\end{proof}

Proposition~\ref{prop:bilivel-reformulation} shows that continuous submodular minimization over $\set{X}$ can be transformed into a discrete submodular minimization problem provided that the value function is computable. However, when directly applying Proposition~\ref{prop:bilivel-reformulation} to $f$, the inner problem in \eqref{eq:bilevel-reformulation} is generally a nonconvex quadratic program regardless of the size of the subbox. 
\subsection{Convex approximation by a diagonal quadratic}\label{sec:convex-approximation}
To make the inner problems convex in \eqref{eq:bilevel-reformulation}, we approximate $f$ on each box by adding a separable quadratic term that penalizes the distance of each variable from the midpoint of its interval. Specifically, define a continuous function $\phi:X\to[0,1/4]$ by
\[\phi(t)=\begin{cases}
	0& \text{ if }t=0 \text{ or }1\\
	\left(\dfrac{t-\bar{a}_k}{w_k}\right)^2& \text{ if } t\in I_k,\;k\in[K-1].
\end{cases}\]
Given a parameter $\lambda\ge0$, we define the function $f_\lambda:\set{X}\to\R$ by
\[ f_\lambda(x):=f(x)+\lambda\sum_{i=1}^n\phi(x_i) \]
 and the value function $v_\lambda:\Omega\to\R$ by
 \[ v_\lambda(\pattern):=\min\left\{ f_\lambda(x):\,x\in\set{B}(\pattern) \right\}. \] 
 We also denote by $\alpha(\pattern):=\{ i\in[n]:\,1\le \pattern_i\le K-1 \}$ the set of variables that range over a nondegenerate interval in $\set{B}(\pattern)$.
 \begin{lemma}\label{lem:convex-approximation}
 	Function $f_\lambda$ and $v_\lambda$ satisfy the following properties:
 	\begin{enumerate}[label=\textup{(\alph*)},nosep,leftmargin=*]
 		\item It holds 
 		\begin{equation}\label{eq:single-bilevel-approximation}
 			\min\left\{f_\lambda(x):\;x\in\set{X}\right\} = \min\left\{ v_\lambda(\pattern):\; \pattern\in\Omega \right\}.
 		\end{equation}
 		\item The parametric value function $v_\lambda$ is submodular over $\Omega$.
 		\item For all $\pattern\in\Omega$,
 		\begin{equation}\label{eq:tolerance-single}
 			f^*\le v_\lambda(\pattern)\le \min\left\{ f(x):x\in\set{B}(\pattern) \right\}+\frac{n\lambda}{4}. 
 		\end{equation}
 		\item Function $f_\lambda$ is a convex quadratic function over $\set{B}(\pattern)$ for all $\pattern\in\Omega_\lambda$, where
 		\[ \Omega_\lambda=\left\{ \pattern\in\Omega:\;Q_{\alpha\alpha}+\lambda\Diag\left[\left( w_{\pattern_i} \right)_{i\in\alpha}\right]^{-2} \succeq 0 \text{ for }\alpha=\alpha(\pattern)\right\}. \]
 	\end{enumerate}
 \end{lemma} 
 \begin{proof}
 	Because $f_\lambda$ is a sum of a submodular function $f$ and several separable functions, it is submodular. Then Part~(a) and (b) follow from Proposition~\ref{prop:bilivel-reformulation}. For Part~(c), since $\phi(t)\le 1/4$ for all $t\in X$, one has $f_\lambda(x)\le f(x)+n\lambda/4$. This implies 
 	\begin{align*}
 		f^*=&\min\{f(x):x\in[0,1]^n\}\le \min\left\{f(x):x\in\set{B}(\pattern) \right\} \\
 		\le &  \min\left\{f_\lambda(x):x\in\set{B}(\pattern) \right\} =v_\lambda(\pattern)\\
 		\le &\min\left\{ f(x)+\frac{n\lambda}{4}:x\in\set{B}(\pattern) \right\}\quad\forall \pattern\in\Omega, 
 	\end{align*}
 	which proves Part~(c). Part~(d) follows from that the Hessian of $f_\lambda/2$ over $\set{B}(\pattern)$ is given by $\displaystyle Q_{\alpha\alpha}+\lambda\Diag\left[\left( w_{\pattern_i} \right)_{i\in\alpha}\right]^{-2}$ for $\alpha=\alpha(\pattern)$.
 \end{proof}
 Lemma~\ref{lem:convex-approximation} shows that the approximation preserves the submodularity of the outer problem. Moreover, the error bound of the convex approximation $f_\lambda$  is at most $n\lambda/4$ and is irrespective of the width of the interval. In contrast, since the diagonal term adds $\lambda/w_{\pattern_i}^2$ to the corresponding entry of $Q_{\alpha\alpha}$, the narrower the interval, the more convexity is gained for the same parameter.
\subsection{Algorithm Description}
The approximation problem can be solved as a discrete submodular minimization problem provided that the value function $v_\lambda(\pattern)$ can be computed, which is the case if $\Omega_\lambda=\Omega$ by Lemma~\ref{lem:convex-approximation}(d).  In particular, given a prescribed tolerance $\epsilon$, this holds if $n\lambda/4\le \epsilon$ and $\lambda/w_{\pattern_i}^2\ge1$ for all $i\in[n]$. The two requirements result in the interval width of the order $w_k=\bigO{\sqrt{\epsilon/n}}$ and thus call for  $\bigO{\sqrt{n/\epsilon}}$ intervals per variable, which is no improvement over a direct discretization of \eqref{eq:zqp} \cite{Bach19}. 

To obtain a favorable complexity, the key observation is that $\Omega_\lambda=\Omega$ is overly needed since not all subboxes are equally possible to contain nearly optimal solutions. Inspired by this observation, we present our sequential submodular minimization algorithm for solving \eqref{eq:zqp}, which is formally stated by Algorithm~\ref{alg:main}.
\begin{algorithm}[H]
	\caption{Sequential submodular minimization for problem \eqref{eq:zqp}}\label{alg:main}
	\begin{algorithmic}[1]
		\Require $Q$ and $q$ satisfying Assumption~\ref{ass:normalization}, breakpoints $a_0<a_1<\dots<a_{K-1}$, an integer $J\ge1$, parameters
		$\lambda_1>\dots>\lambda_J>0$, and tolerances $\kappa_1,\dots,\kappa_J>0$
		\Ensure a point $\hat x\in[0,1]^n$ and a number $\underline f$
		\State $\Psi_1\gets\Omega$
		\For{$j=1,\dots,J$}
		\State $\mu_j\gets\min\{v_{\lambda_j}(\pattern):\pattern\in\Psi_j\}$, and let $\pattern^j$ be a minimizer\label{ln:mu}
		\If{$j<J$}
		\State $\set{S}_j\gets\{\pattern\in\Psi_j: v_{\lambda_j}(\pattern)\le\mu_j+\kappa_j\}$\label{ln:near}
		\State $\Psi_{j+1}\gets\lattHull(\set{S}_j)$\label{ln:hull}
		\EndIf
		\EndFor
		\State $\hat x\gets$ a minimizer of $f_{\lambda_J}$ over $\set{B}(\pattern^J)$\label{ln:final}
		\State \Return $\hat x$ and $\underline f:=\mu_J-\kappa_J$
	\end{algorithmic}
\end{algorithm}
In Algorithm~\ref{alg:main}, we start with the lattice $\Psi_1=\Omega$ and a parameter $\lambda_1$ for which $\Omega_{\lambda_1}=\Omega$. Given a lattice $\Psi_j\subseteq\Omega_{\lambda_j}$, we minimize the approximation $v_{\lambda_j}$ over $\Psi_j$ (Line~\ref{ln:mu})  and collect its nearly optimal solutions $\set{S}_j$ (Line~\ref{ln:near}), where the optimality tolerance is given by parameter $\kappa_j>0$. However, the set $\set{S}_j$ itself cannot be used in the next iteration because it may not be a lattice in general. For this reason, we replace $\set{S}_j$ with its lattice hull $\Psi_{j+1}=\lattHull(\set{S}_j)$~(Line~\ref{ln:hull}) to serve as the feasible region for the subproblem.  From one iteration to the next, since parameter $\lambda_j$ and thus the error bound in Lemma~\ref{lem:convex-approximation}(c) are decreased, the algorithm  increases the accuracy of the approximation and forsakes subboxes  that are impossible to contain good solutions. We also note that the feasible regions of the outer problems form a nested sequence of lattices $\Omega=\Psi_1\supseteq \Psi_2\supseteq\dots\supseteq\Psi_J$.  Finally, from the optimal solution $\pattern^J$ to the last outer problem, we are able to recover a nearly optimal solution $\hat{x}$ to the original problem~\eqref{eq:zqp} and obtain a lower bound $\underline{f}\le f^*$. Throughout the entire process, intervals and parameters are suitably chosen to ensure that $f_{\lambda_j}$ is convex over each $\set{B}(\pattern)$ for all boxes $\pattern\in\Psi_j$ and $j\in[J]$, which renders $v_{\lambda_j}$ computable.

In Section~\ref{sec:analysis-one}, we determine the unspecified parameters in Algorithm~\ref{alg:main} to ensure that the point $\hat{x}$ is $\epsilon$-optimal. Also, it is worth noting that the sets $\Psi_j$ and $\set{S}_j$ may contain exponentially many elements. In Section~\ref{sec:impl}, we show that the steps of Algorithm~\ref{alg:main} can nevertheless be carried out in an efficient way with polynomial complexity guarantee.

\section{Choice of algorithm parameters}\label{sec:analysis-one}

In this section, we specify the intervals and the parameters of Algorithm~\ref{alg:main} and prove its correctness. The analysis
rests on two results. The first one is a second-order necessary condition for nearly optimal points, which
dictates the choice of the intervals and implies that $\pattern\in\Omega_\lambda$ whenever the subbox $\set{B}(\pattern)$ contains a
nearly optimal point. The second one bounds a nonnegative submodular function on the lattice hull of a
set, which implies that the elements of $\lattHull(\set{S}_j)$ are nearly optimal. Combining the two results, we choose the
parameters and prove the correctness of the algorithm.

\subsection{Construction of intervals}\label{sec:interval}
Let $x^*$ be an optimal solution of \eqref{eq:zqp} and let $\alpha$ be the set of its fractional coordinates. Then the second order optimality condition implies that $Q_{\alpha\alpha}\succeq0$. The following proposition quantifies how much of this property is retained at a point that is only nearly optimal. For $t\in[0,1]$, we denote by $\delta(t):=\min\{t,1-t\}$ the distance from $t$ to the bounds 0 and 1. 

\begin{proposition}\label{prop:soc}
	For any $y\in[0,1]^n$ and $\alpha=\{i\in[n]:0<y_i<1\}$,
	\begin{equation}\label{eq:socmat}
		Q_{\alpha\alpha}+(f(y)-f^*)\Diag\left[ \left(\delta(y_i)\right)_{i\in\alpha} \right]^{-2}\succeq0 .
	\end{equation}
\end{proposition}
\begin{proof}
	Take any nonzero $d\in\R^n$ satisfying $d_i=0\;\forall i\notin\alpha$. Let $t=\max_{i\in\alpha} |d_i|/\delta(y_i)$ and $\bar{d}=d/t$.  It follows that $|\bar{d}_i|\le\delta(y_i)\forall i\in[n]$, which implies $y+\bar{d},y-\bar{d}\in[0,1]^{n}$. Since $f$ is quadratic, one has
	\[ f(y+\bar{d})+f(y-\bar{d})=2f(y)+2\bar{d}^\top Q\bar{d}\ge 2f^*. \] Consequently, one has
	\begin{align*}
		0\le& t^2\left[  \bar{d}^\top Q \bar{d}+f(y)-f^*\right]=d_\alpha^\top Q_{\alpha\alpha} d_{\alpha}+(f(y)-f^*)\max_{i\in\alpha}\frac{d_i^2}{\delta(y_i)^2}\\
		\le& d_\alpha^\top Q_{\alpha\alpha} d_{\alpha}+(f(y)-f^*)\sum_{i\in\alpha}\frac{d_i^2}{\delta(y_i)^2}.
	\end{align*}
Because $d_\alpha$ is taken arbitrarily, matrix $\displaystyle Q_{\alpha\alpha}+(f(y)-f^*)\Diag\left[ \left(\delta(y_i)\right)_{i\in\alpha} \right]^{-2}$ is positive semidefinite.
\end{proof}
For $k\in[K-1]$, let $r_k:=\min\left\{ a_{k-1},1-a_k \right\}$ denote the distance of the interval $I_k$ from the bounds 0 and 1. 
\begin{corollary}\label{cor:soc}
	Given $\eta>0$ and $\pattern\in\Omega$, if $\set{B}(\pattern)$ contains a point $y$ such that $f(y)\le f^*+\eta$, then $\pattern \in \Omega_\lambda$ for all $\displaystyle\lambda\ge \eta \max_{i\in\alpha(\pattern)}\frac{w_{\pattern_i}^2}{r_{\pattern_i}^2}$.
\end{corollary}
\begin{proof}
	Let $\alpha=\alpha(\pattern)$. Due to $\delta(y_i)\ge r_{\pattern_i}$ and by assumption $\lambda  w_{\pattern_i}^{-2}\ge \eta r_{\pattern_i}^{-2}$, one obtains that $\lambda  w_{\pattern_i}^{-2}\ge \eta \delta(y_i)^{-2}$ for all $i\in\alpha$. Moreover, since $\eta\ge f(y)-f^*$, one has
	\[ 		Q_{\alpha\alpha}+\lambda\Diag\left[ \left(w_{\pattern_i}\right)_{i\in\alpha} \right]^{-2}\succeq Q_{\alpha\alpha}+(f(y)-f^*)\Diag\left[ \left(\delta(y_i)\right)_{i\in\alpha} \right]^{-2} \succeq 0, \]
	where the last inequality is due to Proposition~\ref{prop:soc}. The conclusion follows from the definition of $\Omega_\lambda$.
\end{proof}
Corollary~\ref{cor:soc} tells us that to make $v_\lambda(\pattern)$ computable, what has to be small is not the width $w_{\pattern_i}$ of an interval, but the ratio $w_{\pattern_i}/r_{\pattern_i}$ between its width and its distance from the bounds.

\begin{figure}[t]
	\centering
	\begin{tikzpicture}[x=14cm,y=1cm,scale=0.85]
		\draw[densely dashed] (0,0)--(0.0625,0);
		\draw[densely dashed] (0.9375,0)--(1,0);
		\draw (0.0625,0)--(0.9375,0);
		\foreach \h in {1,2,3}{\foreach \s in {0,1,2}{
				\pgfmathsetmacro{\a}{2^(-\h-1)*(1+\s/3)}
				\draw (\a,-0.08)--(\a,0.08);
				\draw (1-\a,-0.08)--(1-\a,0.08);}}
		\foreach \t in {0.0625,0.125,0.25,0.5,0.75,0.875,0.9375}{\draw[thick] (\t,-0.16)--(\t,0.16);}
		\fill (0,0) circle (1.6pt);
		\fill (1,0) circle (1.6pt);
		\node[below] at (0,-0.2) {\small $0$};
		\node[below] at (1,-0.2) {\small $1$};
		\node[below] at (0.0625,-0.2) {\small $\tau$};
		\node[below] at (0.9375,-0.2) {\small $1{-}\tau$};
		\node[below] at (0.125,-0.2) {\small $\frac18$};
		\node[below] at (0.25,-0.2) {\small $\frac14$};
		\node[below] at (0.5,-0.2) {\small $\frac12$};
		\node[below] at (0.75,-0.2) {\small $\frac34$};
		\node[below] at (0.875,-0.2) {\small $\frac78$};
	\end{tikzpicture}
	\caption{The breakpoints for $T=4$ and $m=3$: each dyadic interval $[2^{-\nu-1},2^{-\nu}]$, $\nu\in\{1,2,3\}$, and its mirror
		image are divided into three intervals of equal width, which gives $K-1=18$ nondegenerate intervals covering $[\tau,1-\tau]$ with
		$\tau=\frac1{16}$.}
	\label{fig:dyadic}
\end{figure}
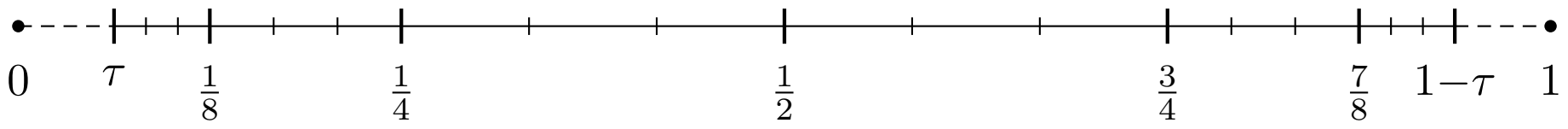

 In light of the above discussion, we consider the following way to partition $[0,1]$. Let $m\ge 1$ and $T\ge 2$ be two integers and set $\tau:=2^{-T}$. For each $\nu\in[T-1]$, we divide the dyadic interval
$[2^{-\nu-1},2^{-\nu}]$ into $m$ intervals of equal width, and we do the same with its mirror image
$[1-2^{-\nu},1-2^{-\nu-1}]$. Formally, the breakpoints are the numbers
\begin{align*}
	\left\{ a_0,a_1,\dots,a_{K-1} \right\}=&\left\{  2^{-\nu-1}\left(1+\frac bm\right):\; \nu\in[T-1],b\in\{0,1,\dots,m\}\right\} \\
	&\bigcup\left\{  1-2^{-\nu-1}\left(1+\frac bm\right):\; \nu\in[T-1], b\in\{0,1,\dots,m\}\right\},
\end{align*}
where $K=2m(T-1)+1$, $a_0=\tau$ and $a_{K-1}=1-\tau$; see Figure~\ref{fig:dyadic} for illustration. 

From now on, the intervals $I_0,I_1,\dots,I_K$ are the ones constructed above, which are determined by the two integers $m$ and $T$. 
\begin{lemma}\label{lem:interval-construction}
	The following statements hold:
	\begin{enumerate}[label=\textup{(\alph*)},nosep,leftmargin=*]
		\item For all $k\in[K-1]$, 
		\begin{equation}\label{eq:wr}
			\frac{w_k}{r_k}\le\frac{1}{m}\qquad\text{and}\qquad w_k\le\frac1{4m}.
		\end{equation}
		\item Let $\lambda\ge0$ and $\pattern\in\Omega$. If the subbox $\set{B}(\pattern)$ contains a point $y$ with $f(y)\le f^*+m^2\lambda$, then
		$\pattern\in\Omega_\lambda$.
		\item There exists $\tilde{\pattern}\in\Omega$ such that for all $\lambda\ge 0$
		\[
		v_\lambda(\tilde{\pattern}) \le  f^*+n\tau^2+\frac{n\lambda}{4}.
		\]
	\end{enumerate}
\end{lemma}
\begin{proof}
	By construction, an	interval contained in $[2^{-\nu-1},2^{-\nu}]$ or in its mirror image has width $2^{-\nu-1}/m$. Moreover, its distance from the bounds is
	at least $2^{-\nu-1}$. This implies \eqref{eq:wr} due to $\nu\ge 1$.  In view of \eqref{eq:wr} and taking $\eta=m^2\lambda$ in Corollary~\ref{cor:soc}, Part~(b) follows. 
	
	To prove Part~(c), we need to control the effect of discarding the points with a coordinate in $(0,\tau)$ or in $(1-\tau,1)$. Let $x^*$ be an optimal solution of \eqref{eq:zqp}. Define $\tilde x\in\set{X}$ by $\tilde x_i=0$ if $x^*_i\in(0,\tau)$,
	$\tilde x_i=1$ if $x^*_i\in(1-\tau,1)$, and $\tilde x_i:=x^*_i$ otherwise. Let $d=\tilde x-x^*$. Then $|d_i|\le\tau$ for
	all $i\in[n]$. Moreover, $d_i\neq0$ only if $0<x_i^*<1$, in which case $\left(\nabla f(x^*)\right)_i=0$ by
	the first-order optimality conditions. This implies $\nabla f(x^*)^\top d=0$. Since $f$ is quadratic,
	\begin{align*}
		f(\tilde x)=f(x^*)+\nabla f(x^*)^\top  d+d^\top  Q d=f^*+d^\top  Q d 
		\le f^*+d^\top d\le f^*+n\tau^2,
	\end{align*}
	where the first inequality is due to \eqref{eq:normalization}.
	Let $\tilde{\pattern}\in\Omega$ be such that $\tilde x\in\set{B}(\tilde{\pattern})$. Then one has 
	\[ v_\lambda(\tilde{\pattern})\le f_\lambda(\tilde x)\le f(\tilde x)+n\lambda/4\le f^*+n\tau^2+\frac{n\lambda}{4}, \]
	where the second inequality is due to \eqref{eq:tolerance-single}. This finishes the proof.
\end{proof}

Note that part~(b) and (c) of Lemma~\ref{lem:interval-construction} involve two different scales. Specifically, the
minimum of $v_\lambda$ over $\Omega$ approximates $f^*$ within $n\tau^2+n\lambda/4$, whereas $f_\lambda$ is convex over a subbox $\set{B}(\pattern)$ provided that $\set{B}(\pattern)$ contains an $m^2\lambda$-optimal solution of \eqref{eq:zqp}. When
$m^2$ is much larger than $n$, the second scale is much coarser than the first one. This gap plays a central role in choosing appropriate parameters of Algorithm~\ref{alg:main}.

\subsection{Choice of parameters}\label{sec:correctness}
In this section, we show that Algorithm~\ref{alg:main} can produce an $\epsilon$-optimal solution under the following conditions on the parameters of the algorithm:
\begin{enumerate}[label=(\textup{C\arabic*}),nosep,leftmargin=*]
	\item\label{C1} $\lambda_1\ge1/(16m^2)$;
	\item\label{C2} $\kappa_j\ge n\tau^2+n\lambda_j/4$ for all $j\in[J]$;
	\item\label{C3} $2n^2\kappa_j\le m^2\lambda_{j+1}$ for all $j\in[J-1]$;
	\item\label{C4} $\kappa_J\le\epsilon$.
\end{enumerate}
Roughly speaking, \ref{C1} ensures that $\Omega_{\lambda_1}=\Omega$, \ref{C2} that the element $\tilde{\pattern}$ of Lemma~\ref{lem:interval-construction} is
never discarded, \ref{C3} that $\Psi_{j+1}\subseteq\Omega_{\lambda_{j+1}}$, and \ref{C4} that the final accuracy is $\epsilon$. They are formalized as the following proposition.

\begin{proposition}\label{prop:parameter-condition}
	Assume that conditions \ref{C1}--\ref{C3} hold, and let $\tilde{\pattern}$ be as in Lemma~\ref{lem:interval-construction}. Then the
	following statements hold for every $j\in[J]$:
	\begin{enumerate}[label=\textup{(\alph*)},nosep,leftmargin=*]
		\item $\tilde\pattern\in\Psi_j$;
		\item $\Psi_j\subseteq\Omega_{\lambda_j}$;
		\item $f^*\le\mu_j\le f^*+\kappa_j$.
	\end{enumerate}
\end{proposition}

\begin{proof}
	We first observe that Part~(a) implies Part~(c) for all $j\in[J]$. Indeed, one first has \[\mu_j=\min_{\pattern \in\Psi_j}v_{\lambda_j}(\pattern)\ge f^* \]
	in view of \eqref{eq:tolerance-single}. Moreover, if $\tilde{\pattern}\in\Psi_j$, then Lemma~\ref{lem:interval-construction} and \ref{C2} give
	\begin{equation}\label{eq:bound-induction}
		\mu_j\le v_{\lambda_j}(\tilde{\pattern})\le f^*+n\tau^2+\frac{n\lambda_j}{4}\le f^*+\kappa_j. 
	\end{equation}
	
	We now prove Part~(a) and Part~(b) by induction on $j$. In the base case where $j=1$, the initialization of Algorithm~\ref{alg:main} gives $\Psi_1=\Omega$ and thus Part~(a). Moreover, by \eqref{eq:wr} and \ref{C1}, every $k\in[K-1]$ satisfies $\lambda_1/w_{k}^2\ge 16m^2\lambda_1\ge1$. This implies that $Q_{\alpha\alpha}+\lambda_1\Diag\left[ \left(w_{\pattern_i}\right)_{i\in\alpha} \right]^{-2}\succeq Q_{\alpha\alpha}+I\succeq 0$ for every $\pattern\in\Omega$ and $\alpha=\alpha(\pattern)$, where the last matrix inequality follows from \eqref{eq:normalization}. Hence, $\Omega_{\lambda_1}=\Omega$ by the definition of $\Omega_{\lambda_1}$.
	
	Next, we assume Part~(a) and Part~(b) (and thus Part~(c)) hold for a given $j\in[J-1]$. By~\eqref{eq:bound-induction} and $f^*\le \mu_j$, we have $v_{\lambda_j}(\tilde{\pattern})\le \mu_j+\kappa_j$. Thus by Line~\ref{ln:near} of Algorithm~\ref{alg:main}, $\tilde{\pattern}\in\set{S}_j\subseteq \lattHull(\set{S}_j)=\Psi_{j+1}$, which is Part~(a) for $j+1$. To prove Part~(b) for $j+1$, we take any $\pattern\in\Psi_{j+1}=\lattHull(\set{S}_j)$. Then applying Corollary~\ref{cor:error-lattice-hull} to the nonnegative submodular function $v_{\lambda_{j}}-f^*$, one can find a $\hat{\pattern}\in\set{S}_j$ such that $\left[v_{\lambda_{j}}(\pattern)-f^*\right]\le n^2\left[v_{\lambda_{j}}(\hat{\pattern})-f^*\right]$. Moreover, by the definition of $\set{S}_j$, one has $v_{\lambda_j}(\hat{\pattern})-f^*\le \mu_j+\kappa_j-f^*\le 2\kappa_j$, where the last inequality is due to Part~(c). Therefore by \ref{C3}, $\pattern\in\Psi_{j+1}$ satisfies \[v_{\lambda_j}(\pattern)-f^*\le2 n^2 \kappa_j\le m^2\lambda_{j+1}.\]
	Take $\bar{y}\in\argmin\{f_{\lambda_j}(y):\,y\in\set{B}(\pattern)\}$. Then $f(\bar y)\le f_{\lambda_j}(\bar y)=v_{\lambda_j}(\pattern)\le f^*+m^2\lambda_{j+1}$. This implies $\pattern\in\Omega_{\lambda_{j+1}}$ by Lemma~\ref{lem:interval-construction} and completes the induction.
\end{proof}

It remains to specify parameters that satisfy conditions \ref{C1}--\ref{C4}. Given the parameter of optimality tolerance $\epsilon\in(0,1)$, we choose 
\begin{equation}\label{eq:parameter-choice}
	\hspace{-1.em}\begin{aligned}  
		&m=\left\lceil2n^{3/2}\right\rceil,T=\max\left\{2,\left\lceil\log_4\frac{2n}{\epsilon}\right\rceil\right\}, J=\max\left\{1,\left\lceil\log_4\frac{1}{32n^2\epsilon}\right\rceil\right\},\\
		&\lambda_j=\frac{1}{4^{j+1}m^2},\; \kappa_j=\frac{n}{4^T}+\frac{n\lambda_j}{4}\quad\forall j\ge 1.
	\end{aligned}
\end{equation}

\begin{theorem}\label{thm:correctness}
	Conditions~\ref{C1}--\ref{C4} hold for the choice of $m$, $T$, $J$, $\lambda_j$ and $\kappa_j$ in~\eqref{eq:parameter-choice}. Moreover, with this choice, the point $\hat{x}$ and the number $\underline{f}$ returned by Algorithm~\ref{alg:main} satisfy
	\[
	\underline f\le f^* \le f(\hat x) \le \underline f+\epsilon .
	\] 
\end{theorem}
\begin{proof}
	We first verify that conditions \ref{C1}--\ref{C4} hold for the choice of  parameters. Note that \ref{C1} and \ref{C2} hold with equality since $\tau^2=4^{-T}$. Moreover, since $T\ge \log_4\frac{2n}{\epsilon}$ and $J=\left\lceil \log_4\frac{1}{32n^2\epsilon}\right\rceil$, one has
	\[ \kappa_J=\frac{n}{4^T}+\frac{n\lambda_{J}}{4}=\frac{n}{4^T}+\frac{n}{4^{J+2}m^2}\le \frac{n}{4^T}+\frac{1}{64n^24^J}\le \frac{\epsilon}{2}+\frac{\epsilon}{2}=\epsilon, \]
	which gives \ref{C4}. To see that \ref{C3} also holds, for all $j\in[J-1]$, we bound 
	\[ 2n^2\kappa_j-m^2\lambda_{j+1}=2n^2\kappa_j-\frac{1}{4^{j+2}}\le \frac{2n^3}{4^T}+\frac{2n^2}{64n^24^j}-\frac{1}{4^{j+2}}\le n^2\epsilon-\frac{1}{2}\frac{1}{4^{J+1}}\le0. \]

	By Proposition~\ref{prop:parameter-condition}(c) for $j=J$, we have $\underline f=\mu_J-\kappa_J\le f^*$. Since $\hat x$ minimizes $f_{\lambda_J}$
	over $\set{B}(\pattern^J)$, one can deduce from \ref{C4} that
	$f(\hat x)\le f_{\lambda_J}(\hat x)=v_{\lambda_J}(\pattern^J)=\mu_J=\underline f+\kappa_J\le\underline f+\epsilon$.
\end{proof}

\section{Implementation and Complexity Analysis}\label{sec:impl}
 In this section, we show how the related subroutines are implemented  and derive their complexity. Two ingredients play an important role in implementation. The first one is the representation of a sublattice of $\Omega$ by its boundary
functions \cite{QT08}. The second one is the classical reduction of minimizing a submodular function over a finite lattice to BSM \cite{Schrijver00,IFF01}.  Building on these two ingredients, we estimate the number of convex quadratic programs and the arithmetic operations required
by the algorithm.

\subsection{Computing lattice hulls by boundary functions}\label{sec:hullalg}
Let $\set{K}:=\{0,1,\dots,K\}$. Following \cite{QT08}, we define the \emph{boundary functions} of a nonempty set
$\set{S}\subseteq\Omega$ as
\begin{equation}\label{eq:bf}
	c^{\set{S}}_{i\ell}(a):=\min\bigl\{s_\ell: s\in\set{S}, s_i\ge a\bigr\},\quad i,\ell\in[n], a\in\R,
\end{equation}
where the minimum over the empty set is $+\infty$. Clearly, each function $c^{\set{S}}_{i\ell}$ is nondecreasing. For fixed $i$ and $a$,
we collect the $n$ values \eqref{eq:bf} in the vector
\[
c^{\set{S}}_i(a):=\bigl(c^{\set{S}}_{i1}(a),\dots,c^{\set{S}}_{in}(a)\bigr)^\top.
\]We say that $c^{\set{S}}_i(a)$ is \emph{finite} if the feasible region in \eqref{eq:bf} is nonempty. Otherwise, all its entries are equal to $+\infty$. 
Proposition~\ref{prop:boundary-func-description} below shows that the lattice hull of a set can be expressed in terms of the boundary functions.

\begin{proposition}[Queyranne and Tardella \cite{QT08}, Theorem~11]\label{prop:boundary-func-description}
	 The following statements hold.
	\begin{enumerate}[label=\textup{(\alph*)},nosep,leftmargin=*]
		\item For any $\set{S}\subseteq\Omega$, $\lattHull(\set{S})=\bigl\{p\in\Omega: p_\ell\ge c^{\set{S}}_{i\ell}(p_i),\;\forall i,\ell\in[n]\bigr\}$.
		\item For any $\set{S},\set{S}'\subseteq \Omega$,  $\lattHull(\set{S})=\lattHull(\set{S}')$ if and only if $c_{i\ell}^{\set{S}}=c_{i\ell}^{\set{S'}}$, for all $i,\ell\in[n]$.
		\item For any $\pattern\in\Omega$ and any lattice $\Psi\subseteq\Omega$, one has $\cl(\pattern;\Psi)=\bigjoin_{i\in[n]}c_i^\Psi(\pattern_i)$. 
	\end{enumerate}
\end{proposition}
\begin{proof}
	By the definition \eqref{eq:bf}, an element
	$s\in\set{S}$ with $s_i\ge p_i$ and $s_\ell\le p_\ell$ exists if and only if $c^{\set{S}}_{i\ell}(p_i)\le p_\ell$. Thus, Part~(a) follows directly from Proposition~\ref{prop:caratheodory}. 
	To prove Part~(b), it suffices to prove that  $\set{S}$ and $\lattHull(\set{S})$ have the same boundary functions. We first observe that for any $a\in\R$, one has
	\begin{equation}\label{eq:least-element}
		c^{\set{S}}_i(a)=\bigmeet\bigl\{s\in\set{S}: s_i\ge a\bigr\}.
	\end{equation} Since the vector $c^{\set{S}}_i(a)$ is a meet of elements of $\set{S}$, it belongs to
	$\lattHull(\set{S})$. Moreover, every $p\in\lattHull(\set{S})$ with $p_i\ge a$ satisfies
	$p_\ell\ge c^{\set{S}}_{i\ell}(p_i)\ge c^{\set{S}}_{i\ell}(a)$ for all $\ell\in[n]$ by Part~(a) and by the monotonicity of $c^{\set{S}}_{i\ell}$, which proves $c_i^{\set{S}}=c_i^{\lattHull(\set{S})}$.  By~\eqref{eq:least-element},  the join $\bigjoin_{i\in[n]}c_i^\Psi(\pattern_i)$ belongs to $\Psi$ and dominates $\pattern$. Moreover, every element of
	$\Psi$ that dominates $\pattern$ also dominates each vector $c^\Psi_i(\pattern_i)$. This proves Part~(c).
\end{proof}
 Since a lattice hull of a set $\set{S}\subseteq\Omega$ may contain as many as $(K+1)^n$ elements, it is not ideal to figure out and store all elements of $\lattHull(\set{S})$ as a list directly. Alternatively, Part~(b) of Proposition~\ref{prop:boundary-func-description} shows that the boundary function can fully characterize the lattice hull of $\set{S}$. Thus, computing $\lattHull(\set{S})$ amounts to computing $c^{\set{S}}$, which can be identified as a table of $n^2(K+1)$ elements. With such a table available, testing whether a given point $p\in\Omega$ belongs to $\lattHull(\set{S})$ can be reduced to $n^2$ comparisons as specified in Part~(a); see example below for illustration.  In the remainder of this section, we adopt this alternative representation and show how to implement Algorithm~\ref{alg:main} through this representation by boundary functions. 

\begin{examplecont}
	Consider again the set $\set{S}$ of Example~\ref{ex:hull}, for which $n=2$ and $K=4$. The boundary functions \eqref{eq:bf} of $\set{S}$ are given in the table
	\[
	\renewcommand{\arraystretch}{1.2}
	\begin{array}{c|ccccc}
		a & 0 & 1 & 2 & 3 & 4\\\hline
		c^{\set{S}}_{11}(a) & 1 & 1 & 2 & 3 & +\infty\\
		c^{\set{S}}_{12}(a) & 1 & 1 & 1 & 1 & +\infty\\
		c^{\set{S}}_{21}(a) & 1 & 1 & 1 & 2 & 2\\
		c^{\set{S}}_{22}(a) & 1 & 1 & 2 & 4 & 4
	\end{array}
	\]
	In Proposition~\ref{prop:boundary-func-description}(a), the conditions $p_1\ge c^{\set{S}}_{11}(p_1)$ and $p_2\ge c^{\set{S}}_{22}(p_2)$ restrict $p_1$ to
	$\{1,2,3\}$ and $p_2$ to $\{1,2,4\}$, the condition $p_1\ge c^{\set{S}}_{21}(p_2)$ excludes $(1,4)$, and the condition
	$p_2\ge c^{\set{S}}_{12}(p_1)$ is redundant. These conditions provide full characterization of $\lattHull(\set{S})$. In accordance with Proposition~\ref{prop:boundary-func-description}(c), one can directly verify that for $\pattern=(1,3)$, $\cl(\pattern;\lattHull(\set{S}))=(2,4)$.
\end{examplecont}
\subsection{Minimization of a value function over a finite lattice}\label{sec:sfm}
Throughout this subsection,  we assume that $\Psi\subseteq\Omega$ is a nonempty sublattice that is given by its boundary functions $c^{\Psi}$. Let
$\lambda\ge0$ be fixed. For $i,\ell\in[n]$ and $a,u\in\set{K}$, we consider the minimization problem
\begin{equation}\label{eq:SM}
	\vartheta_{i\ell}(a,u) := \min\bigl\{v_\lambda(\pattern): \pattern\in\Psi, \pattern_i\ge a, \pattern_\ell\le u\bigr\},
\end{equation}
with the convention that $\vartheta_{i\ell}(a,u)=+\infty$ if the problem is infeasible. All the minimization problems that arise in
the implementation of Algorithm~\ref{alg:main} are of this form. Indeed, for $a=0$ and $u=K$, problem \eqref{eq:SM} is the minimization of
$v_\lambda$ over $\Psi$, which is the problem in line~\ref{ln:mu} of Algorithm~\ref{alg:main} for $\Psi=\Psi_j$. The problems
with a nontrivial lower bound and upper bound will also be used in Section~\ref{sec:computing-lattice-hull} for computing lattice hulls through boundary functions. Note that \eqref{eq:SM} is a submodular minimization problem. Indeed, the feasible set of
\eqref{eq:SM} is the intersection of $\Psi$ with a product of chains and is therefore a lattice of $\Omega$. Moreover, the objective
function is submodular by Lemma~\ref{lem:convex-approximation} and can be evaluated by solving a convex quadratic program in $\bigO{n^3}$. Next, we show that with access to the boundary function $c^{\Psi}$, how to solve \eqref{eq:SM} by reducing it to a set/binary submodular minimization problem (BSM) in polynomial time.

 We now present the generic reduction idea for minimizing a submodular function over a finite lattice. Specifically, consider $\min\left\{ g(\pattern):\,\pattern\in\set{S}\right\}, $ where $\set{S}\subseteq\Omega$ is a nonempty lattice with least element $\underline{p}$
and greatest element $\overline{p}$, and $g:\set{S}\to\R$ is a submodular function. The ground set of the reduction is defined as
\[
E:=\bigl\{(i,k): i\in[n], \underline{p}_i<k\le\overline{p}_i\bigr\}.
\]
For the insights behind the construction, a set $A\subseteq E$ corresponds to a list of requirements ``$\pattern_i\ge k$'', $(i,k)\in A$. Let $\pattern(A)\in\Omega$ be
the vector with entries $[\pattern(A)]_i:=\max\left\{\{\underline{p}_i\}\cup\{k:(i,k)\in A\}\right\}$. In addition, let $\sigma^A:=\cl(\pattern(A);\set{S})$,  which corresponds to the least element of $\set{S}$ that meets all the requirements listed in $A$. Such $\sigma^A$ is well defined because $\pattern(A)$ is dominated by $\overline{p}$. Finally, define the set function $G:2^E\to\R$ by
\begin{equation}\label{eq:G}
	G(A):=g(\sigma^A)+M\left(\,\sum_{i\in[n]}\bigl(\sigma^A_i-\underline{p}_i\bigr)-|A|\right), 
\end{equation}
where $M$ is a sufficiently large number satisfying $M\ge g(\sigma)-g(\sigma')$ for all
$\sigma,\sigma'\in\set{S}$. The sum in \eqref{eq:G} can be interpreted as the total number of requirements met by $\sigma^A$. In this sense, the second term charges the penalty $M$
for every requirement that is met by $\sigma^A$ without being listed in $A$. This penalty term turns out to be nonnegative by construction. Moreover, since $M$ is at least as large as the difference between any two values of $g$, the penalty outweighs any possible gain from $g$. Consequently,  the penalty term vanishes at optimality, that is, the optimal $A$ corresponds to a complete list of the requirements met by an element of $\set{S}$.

\begin{proposition}\label{prop:sfm}
	The set function $G$ defined in \eqref{eq:G} is submodular. Moreover, one has
	\begin{enumerate}[leftmargin=*,label=\textup{(\alph*)},nosep]
		\item $\min\left\{ G(A):\,A\subseteq E\right\}=\min\left\{ g(\sigma):\,\sigma\in\set{S} \right\}$ and
		\item $\sigma^A\in\argmin\left\{ g(\sigma):\,\sigma\in\set{S} \right\}$ for every minimizer $A$ of $G$.
	\end{enumerate} 
\end{proposition}

The above construction has its roots in the classical reduction of submodular minimization over a lattice to BSM (see \cite[Section~6]{Schrijver00}, \cite[Section~6]{IFF01} and \cite[Chapter~49]{SchrijverBook}), which is presented there in different forms for our purposes. For completeness, the proof of
Proposition~\ref{prop:sfm} is given in Appendix~\ref{app:sfm}.

To apply this reduction to problem \eqref{eq:SM}, we need the least and the greatest element of its feasible set, as
well as the least feasible element that dominates a given vector. The next lemma shows that all of them can be obtained directly
from the boundary functions of $\Psi$.
\begin{lemma}\label{lem:BSM}
	Given $i,\ell\in[n]$ and $a,u\in\set{K}$, let $\set{S}:=\{\pattern\in\Psi: \pattern_i\ge a, \pattern_\ell\le u\}$ be the feasible set of
	problem \eqref{eq:SM}. Then the following statements hold.
	\begin{enumerate}[label=\textup{(\alph*)},nosep, leftmargin=*]
		\item The set $\set{S}$ is nonempty if and only if $c^\Psi_{i\ell}(a)\le u$.
		\item If $\set{S}$ is nonempty, then its least element is $\underline{p}=c^\Psi_i(a)$, and its greatest element is the vector $\overline{p}$ with entries
		$\overline{p}_k:=\max\{b\in\set{K}: c^\Psi_{k\ell}(b)\le u\}$, $k\in[n]$.
		\item If $\set{S}$ is nonempty and $\pattern\in\Omega$ satisfies $\underline{p}\le\pattern\le\overline{p}$, then the least element of $\set{S}$ that dominates
		$\pattern$ is $\underline{p}\join\left[\bigjoin_{k\in[n]}c^\Psi_k(\pattern_k)\right]$.
	\end{enumerate}
\end{lemma}

\begin{proof}
	Part~(a) and $\underline{p}=c_i^\Psi(a)$ follow directly from the definition of boundary functions and Proposition~\ref{prop:caratheodory}. Let $\tilde{p}$ denote the greatest element of $\set{S}$. Since $\tilde{p}\in\Psi$, one has for all $k\in[n]$ that $\tilde{p}\ge c^\Psi_k(\tilde{p}_k)$, which implies $c^\Psi_{k\ell}(\tilde{p}_k)\le\tilde{p}_\ell\le u$ and thus $\tilde{p}_k\le \overline{p}_k$. On the other hand, the vector 	$\sigma:=\underline{p}\join c^\Psi_k(\overline{p}_k)\in\Psi$ satisfies $\sigma_i\ge\underline{p}_i\ge a$ and	$\sigma_\ell=\max\{\underline{p}_\ell,c^\Psi_{k\ell}(\overline{p}_k)\}\le u$. Hence, $\sigma\in\set{S}$ and $\overline{p}_k\le\sigma_k\le\tilde{p}_k$. This proves $\tilde{p}=\overline{p}$.
	
	For Part~(c), let $\sigma:=\underline{p}\join\left[\bigjoin_{k\in[n]}c^\Psi_k(\pattern_k)\right]$. Since  $\overline{p}\in\Psi$ satisfies $\overline{p}_k\ge\pattern_k$ for all $k\in[n]$, one has $c^\Psi_k(\pattern_k)\le\overline{p}$. Hence $\sigma\in\Psi$ and $\underline{p}\le\sigma\le\overline{p}$, which implies $\sigma_i\ge a$ and $\sigma_\ell\le u$, that is, $\sigma\in\set{S}$. Moreover, one has $\sigma_k\ge\left[c^\Psi_k(\pattern_k)\right]_k\ge\pattern_k$ for all $k\in[n]$. Finally, for every $\pattern'\in\set{S}$ with $\pattern'\ge\pattern$, one must have $\pattern'\ge \underline{p}$ and $\pattern'\ge\cl(\pattern;\Psi)= \bigjoin_{k\in[n]}c^\Psi_k(\pattern_k)$, where the latter is due to Proposition~\ref{prop:boundary-func-description}. 	This implies $\pattern'\ge\sigma$ and proves Part~(c).
\end{proof}
In summary, problem \eqref{eq:SM} can be solved as follows. If $c_{i\ell}(a)>u$, the problem is infeasible. Otherwise, we compute the
least element $\underline{p}$ and the greatest element $\overline{p}$ of its feasible set $\set{S}$ according to Lemma~\ref{lem:BSM}(b).  We then apply
the reduction described above to $\set{S}$, the function $g:=v_\lambda$, and the number
\begin{equation}\label{eq:M}
	M:=2n+2\|q\|_1+\frac{n\lambda}{4}.
\end{equation}
This number indeed satisfies the requirement on $M$: since $|f(x)|\le n+\|q\|_1$ for all $x\in[0,1]^n$, the bounds
\eqref{eq:tolerance-single} give $v_\lambda(\sigma)-v_\lambda(\sigma')\le M$ for all $\sigma,\sigma'\in\Omega$. Consequently, by Proposition~\ref{prop:sfm},
$\vartheta_{i\ell}(a,u)$ can be calculated by minimizing a submodular set function $G$ defined in \eqref{eq:G} over the ground set
$E$ with $|E|\le nK$. Moreover,  by
Lemma~\ref{lem:BSM}(c), we have for all $A\subseteq E$ that
\[
\sigma^A=\underline{p}\join\left[\bigjoin_{k\in[n]}c^\Psi_k\bigl(\left[\pattern(A)\right]_k\bigr)\right].
\]
Therefore, with $c^\Psi$ available, one evaluation of $G$ takes $\bigO{n^2+nK}$ arithmetic
operations to obtain $\pattern(A)$ and $\sigma^A$ and $\bigO{n^3}$ arithmetic operations to compute $v_\lambda(\sigma^A)$ by solving a convex quadratic program~\cite{PH23}, provided that $\Psi\subseteq \Omega_\lambda$.

\subsection{Computing the lattice hull of a sublevel set}\label{sec:computing-lattice-hull}
We now show how to implement Line~\ref{ln:hull} of Algorithm~\ref{alg:main}. As in Section~\ref{sec:sfm}, we assume $\Psi\subseteq\Omega$ is a nonempty lattice that is given by its boundary function $c^\Psi$. Let $\lambda>0$ be fixed. In addition, let
\begin{equation}\label{eq:sublevel}
	\set{S}:=\bigl\{\pattern\in\Psi: v_\lambda(\pattern)\le\theta\bigr\}
\end{equation}
where $\lambda>0$, and $\theta\in\R$ makes $\set{S}\neq\emptyset$. By Proposition~\ref{prop:boundary-func-description}, $\lattHull(\set{S})$ can be described by its boundary function $c^{\set{S}}$. Note that $\set{S}$ is only given implicitly as a sublevel set and may have exponentially many elements. To compute the $n^2(K+1)$ values
$c^{\set{S}}_{i\ell}(a)$, we need the following lemma, which relates the epigraph of $c^{\set{S}}_{i\ell}$ to $\vartheta_{i\ell}$ defined in \eqref{eq:SM}. 
\begin{lemma}\label{lem:epi-boundary-function}
	Let $\set{S}$ be given in \eqref{eq:sublevel} and $u\in\R$ be fixed. Then for any $i,\ell\in[n]$ and $a\in\{0,1,\dots,K\}$, one has 
		$c^{\set{S}}_{i\ell}(a)\le u$ if and only if $\vartheta_{i\ell}(a,u)\le\theta$. 
\end{lemma}
\begin{proof}
	Because $c^{\set{S}}_{i\ell}(a)=\min\{s_\ell:s\in\set{S}, s_i\ge a\}$, by definition of $\set{S}$, one has $c^{\set{S}}_{i\ell}(a)\le u$  if and only if  there exists $s\in\Psi$ such that $v_\lambda(s)\le \theta$, $s_i\ge a$ and $s_\ell\le u$, which is further equivalent to $\vartheta_{i\ell}(a,u)\le\theta$.
\end{proof}
Since $c_{i\ell}^{\set{S}}$ is monotone, Lemma~\ref{lem:epi-boundary-function} inspires us to compute the value of $c_{i\ell}^{\set{S}}(a)$ by bisection over $u$, which leads to Algorithm~\ref{alg:hull}.

\begin{algorithm}[H]
	\caption{Boundary functions of the lattice hull of the sublevel set \eqref{eq:sublevel}}\label{alg:hull}
	\begin{algorithmic}[1]
		\Require the boundary functions $c$ of a sublattice $\Psi\subseteq\Omega$, a parameter $\lambda\ge0$, and a threshold $\theta$
		such that the set $\set{S}$ in \eqref{eq:sublevel} is nonempty
		\Ensure the boundary functions $c^{\set{S}}$ of $\lattHull(\set{S})$
		\ForAll{$i,\ell\in[n]$ and $a\in\{0,1,\dots,K\}$}
		\If{$\vartheta_{i\ell}(a,K)>\theta$}\label{ln:test} \Comment{no $s\in\set{S}$ satisfies $s_i\ge a$}
		\State $c^{\set{S}}_{i\ell}(a)\gets+\infty$
		\Else
		\State $\underline u\gets0$, \ $\overline u\gets K$\label{ln:init} \Comment{bisection: $\underline u\le c^{\set{S}}_{i\ell}(a)\le\overline u$}
		\While{$\underline u<\overline u$}\label{ln:while}
		\State $u\gets\lfloor(\underline u+\overline u)/2\rfloor$
		\If{$\vartheta_{i\ell}(a,u)\le\theta$}
		\State $\overline u\gets u$
		\Else
		\State $\underline u\gets u+1$
		\EndIf
		\EndWhile
		\State $c^{\set{S}}_{i\ell}(a)\gets\overline u$\label{ln:set}
		\EndIf
		\EndFor
		\State \Return $c^{\set{S}}$
	\end{algorithmic}
\end{algorithm}
\begin{lemma}\label{lem:number-bsm}
	Algorithm~\ref{alg:hull} returns the boundary functions $c^{\set{S}}$ of $\lattHull(\set{S})$ by solving $\bigO{n^2K\log(K)}$ problems of the form \eqref{eq:SM}.
\end{lemma}
\begin{proof}
	Take arbitrary but fixed $i,\ell\in[n]$ and $a\in\{0,1,\dots,K\}$. By Lemma~\ref{lem:epi-boundary-function}, the condition in Line~\ref{ln:test} holds if and only if $c_{i\ell}^\set{S}(a)>K$, that is, $c_{i\ell}^{\set{S}}(a)=\infty$. Otherwise, Lemma~\ref{lem:epi-boundary-function} ensures that the bisection in Line~\ref{ln:init}--\ref{ln:set} maintains the relation $\underline{u}\le c_{i\ell}^{\set{S}}\le \overline{u}$, and it terminates with $\underline{u}=c_{i\ell}^{\set{S}}= \overline{u}$. Since the number $\overline{u}-\underline{u}+1$ of candidate values is initially $K+1$ and is reduced by half for every pass of the loop, at most $\bigO{\log(K)}$ values $\vartheta_{i\ell}(a)$ are computed throughout the algorithm. This completes the proof.
\end{proof}
\subsection{Complexity}\label{sec:complexity}
Putting all pieces together, we now describe the implementation of Algorithm~\ref{alg:main}, where the lattices $\Psi_j$ are stored by their boundary functions $c^{\Psi_j}$. For $\Psi_1=\Omega$, we have $c^{\Psi_1}_{i\ell}(a)=a$ if $\ell=i$ and $c^{\Psi_1}_{i\ell}(a)=0$ otherwise for all $i,\ell\in[n]$ and $a\in\set{K}$.  The problem in Line~\ref{ln:mu} has the form \eqref{eq:SM} with $\Psi=\Psi_j\subseteq \Omega_{\lambda_j}$, $\lambda=\lambda_j$, $a=0$, $u=K$ and arbitrary indices $i$ and $\ell$. Thus, it can be solved as described in Section~\ref{sec:sfm}, which yields $\mu_j$ and
$\pattern^j$. Lines~\ref{ln:near} and~\ref{ln:hull} are implemented implicitly through boundary functions by a call of Algorithm~\ref{alg:hull} with $c=c^{\Psi_j}$, $\lambda=\lambda_j$ and $\theta=\mu_j+\kappa_j$. Indeed, with such specification, the sublevel set~\eqref{eq:sublevel} becomes $\set{S}_j$. Thus by Lemma~\ref{lem:number-bsm}, the algorithm returns $c^{\set{S}_j}$ which is also the boundary function of $\lattHull(\set{S}_j)=\Psi_{j+1}$.

We give the complexity of Algorithm~\ref{alg:main} with the above implementation.
\begin{theorem}\label{thm:main}
	Consider problem~\eqref{eq:zqp} with a Z-matrix $Q$. For any $\epsilon\in(0,1/2)$, a point $\hat{x}\in[0,1]^n$ and a number $\underline{f}$ satisfying
	\begin{equation}\label{eq:output}
		\underline{f}\le f^*\le f(\hat{x})\le \underline{f}+\epsilon\norm{\infty}{Q}
	\end{equation}
	can be computed by Algorithm~\ref{alg:main} in $\bigO{n^{29/2}\log^8(n/\epsilon)}$ time.
\end{theorem}

\begin{proof}
	Dividing $f$ by $\|Q\|_\infty$, we may assume that Assumption~\ref{ass:normalization} holds for \eqref{eq:zqp}. We implement Algorithm~\ref{alg:main}
	as described above with intervals and parameters specified in~\eqref{eq:parameter-choice}. By Theorem~\ref{thm:correctness}, the output satisfies~\eqref{eq:output}. It remains to bound the complexity of the algorithm.
	
	Since Algorithm~\ref{alg:main} has $J$ iterations, by Lemma~\ref{lem:number-bsm}, the number $n_{\text{BSM}}$ of problems~\eqref{eq:SM} solved by the algorithm is given by $n_{\text{BSM}}= J\cdot\bigO{n^2K\log(K)}$. Moreover, since $J\le T=\bigO{\log(n/\epsilon)}$ and $K=2m(T-1)+1=\bigO{n^{3/2}\log(n/\epsilon)}$ by \eqref{eq:parameter-choice}, one has 
	\begin{align*}
		n_{\text{BSM}}= \bigO{n^{7/2}\log^2(n/\epsilon)\log(n^{3/2}\log(n/\epsilon))}=\bigO{n^{7/2}\log^3(n/\epsilon)}.
	\end{align*} 
	 As shown in Section~\ref{sec:sfm}, problem \eqref{eq:SM} is a BSM problem on a ground set of at most $nK$ elements. With the algorithm proposed by \cite{EN26}, each such BSM can be solved with $\bigO{(nK)^2\log(nK)}$ calls of the BSM evaluation oracle and $\bigO{(nK)^4\log^{\bigO{1}}(nK)}$ additional arithmetic operations. Moreover, following the comments after Lemma~\ref{lem:BSM}, one call of the BSM evaluation oracle $G(\cdot)$ takes $\bigO{n^2+nK+n^3}$ arithmetic operations by Proposition~\ref{prop:parameter-condition}(b). Consequently, one BSM problem~\eqref{eq:SM} can be solved in time 
	 \begin{align*}
	 	T_{\text{BSM}}=&\bigO{(nK)^2\log(nK)} \cdot \bigO{n^2+nK+n^3} +\bigO{(nK)^4\log^{\bigO{1}}(nK)}\\
	 	=&\bigO{n^{11}\log^5(n/\epsilon)}.
	 \end{align*}
	 Therefore, the total time spent on solving BSM problems is given by \[n_{\text{BSM}}\cdot T_{\text{BSM}}=\bigO{n^{29/2}\log^8(n/\epsilon)}.\]
	 
	 The remaining computations, including the determination of the least and greatest element of each feasible set according to Lemma~\ref{lem:BSM} and the bisection in Algorithm~\ref{alg:hull}, are dominated by the BSM solving time. This finishes the proof.
\end{proof}

Theorem~\ref{thm:main} shows that Algorithm~\ref{alg:main} can be implemented in time polynomial in problem dimensions and $\log(1/\epsilon)$ to compute an $\epsilon$-optimal solution to \eqref{eq:zqp}. We also remark that no attempt is made to optimize the exponents in Theorem~\ref{thm:main}, which are obtained with the algorithm of \cite{EN26}.

For linear programs (LP) with rational data, it is classical that a sufficiently accurate approximate solution determines a basic optimal solution which is also rational \cite{GLS81,KTK80}. For this reason, the ellipsoid methods can solve linear programs in time polynomial in the dimension and the encoding size of the problem data. By the same rationale, we show that Algorithm~\ref{alg:main} is a polynomial algorithm for \eqref{eq:zqp} with rational $Q$ and $q$. We first define the notion of basic solutions for quadratic programs. With slight abuse of notation, for $x\in[0,1]^n$, we define
\[ \alpha(x):=\{i\in[n]:\,0<x_i<1\}\quad\text{and}\quad\beta(x):=\{i\in[n]:\,x_i=1\}. \]
\begin{definition}\label{def:basic-sol}
	A point $x\in[0,1]^n$ is called a \emph{basic solution} to \eqref{eq:zqp} if for $\alpha=\alpha(x)$ and $\beta=\beta(x)$, the matrix $Q_{\alpha\alpha}$ is nonsingular and 
	\[ x_\alpha=-(2Q_{\alpha\alpha})^{-1}\left( q_\alpha+2Q_{\alpha\beta}\one \right). \]
\end{definition}
Note that $x_{\alpha}$ is the unique solution to the system of linear equations given by the stationarity condition $\left[\nabla f(x)\right]_\alpha=0$. By the first order optimality conditions, there must be a basic optimal solution to \eqref{eq:zqp}; see \cite[Theorem~1.3.5]{CPS}. Given $\hat{x}$ reported by Algorithm~\ref{alg:main},  one can move $\hat{x}$ along the nonincreasing direction in the tangent cone and obtains a basic feasible solution to \eqref{eq:zqp} that is no worse than $\hat{x}$. If the optimality tolerance $\epsilon$ is set sufficiently small, more precisely, if $\log(1/\epsilon)$ is proportional to the encoding size of \eqref{eq:zqp}, the resulting basic solution must be optimal. The above conversion renders Algorithm~\ref{alg:main} polynomial for \eqref{eq:zqp} with rational data. We formalize the conclusion as the following theorem and defer the details to Appendix~\ref{app:exact}.
\begin{theorem}\label{thm:exact-poly}
	Assume that $Q$ and $q$ have integer entries. The optimal solution to \eqref{eq:zqp} can be computed in time $\bigO{n^{29/2}L^8}$, where $L$ is the encoding size of $(Q,q)$.
\end{theorem}
Submodular minimization is a cornerstone of discrete optimization and has been  known to be polynomially solvable for decades. In this paper, we show for the first time that polynomial solvability can also be achieved over continuous domains. This result narrows a longstanding gap between the discrete and continuous theories of submodular optimization. We hope that the quadratic case studied here can pave the way toward polynomial algorithms for general continuous submodular minimization.


\newpage
\noindent\textbf{Statement on the Use of Generative AI.}
Generative AI (GPT Astra 6.2, Claude Fable 5.2, and Gemini Neon) was used to assist with literature searches, \LaTeX{} editing, figure generation, and improvements to the exposition. The author takes full responsibility for the accuracy, originality, and integrity of the manuscript.

\bibliographystyle{apalike}
\bibliography{Bibliography}

\appendix
\section{Proof of Proposition~\ref{prop:caratheodory}}
\begin{proof}[Proof of Proposition~\ref{prop:caratheodory}]
	We prove the proposition by (a)$\Rightarrow$(b) $\Rightarrow$(c)$\Rightarrow$ (a). 
	
	 (a) $\Rightarrow$ (b). Let $\set{L}$ be the set of all points $p\in\R^n$ satisfying (b). Note that we trivially have $\set{S}\subseteq\set{L}$. We next show
	that $\set{L}$ is a lattice, which implies $\lattHull(\set{S})\subseteq\set{L}$. Let $p,p'\in\set{L}$ and $(i,\ell)\in[n]\times[n]$. By symmetry, we
	 assume WLOG that $p_i\ge p'_i$. Since $p\in\set{L}$, there exists $s\in\set{S}$ with $s_i\ge p_i=(p\join p')_i$ and $ s_\ell\le p_\ell\le (p\join p')_\ell.$
	Hence, $p\join p'\in\set{L}$. Similarly, assuming $p_\ell\le p'_\ell$, there exists $s\in\set{S}$ with $
	s_i \ge p_i \ge (p\meet p')_i$ and $s_\ell \le p_\ell=(p\meet p')_\ell$, implying  $p\meet p'\in\set{L}$.
	
	(b) $\Rightarrow$ (c). For each pair $(i,\ell)$, let $s^{i\ell}\in\set{S}$ satisfy $s^{i\ell}_i\ge p_i$ and
	$s^{i\ell}_\ell\le p_\ell$. Let $\bar{s}^i=\bigmeet_{\ell\in[n]}s^{i\ell}$ for $i\in[n]$. Then $\bar{s}^i_\ell \le s^{i\ell}_\ell \le p_\ell$ for all $\ell\in[n]$ and $\bar{s}^i_i=\min_{\ell\in[n]}s^{i\ell}_i \ge p_i $. Hence, $\bar{s}^i\le p$ and $\bar{s}^i_i=p_i$ for all $i\in[n]$, which gives $\bigjoin_{i\in[n]}\bar{s}^i=p$.
	
	(c) $\Rightarrow$ (a). This holds because $\lattHull(\set{S})$ is closed under meet and join.
\end{proof}

\section{Proof of Proposition~\ref{prop:sfm}}\label{app:sfm}
In this part, we let $\Pi=\{p\in\Omega:\underline{p}\le p\le\overline{p}\}$. For $p\in\Pi$, let $\cl(p):=\cl(p;\set{S})$ and $E(p):=\{(i,k)\in E:\ k\le p_i\}$.
\begin{lemma}\label{lem:G-submodular}
	The following relations hold for all $A,B\subseteq E$ and $p,p'\in\Pi$:
	\begin{enumerate}[label=\textup{(\roman*)},nosep,leftmargin=*]
		\item $p(A\cup B)=p(A)\join p(B)$, $p(A\cap B)\le p(A)\meet p(B)$ and $A\subseteq E(p(A))$;
		\item $E(p\join p')=E(p)\cup E(p')$ and $E(p\meet p')=E(p)\cap E(p')$;
		\item $|E(p)|=\sum_{i\in[n]}(p_i-\underline{p}_i)$ and $p(E(p))=p$;
		\item $\cl(p)\le\cl(p')$ if $p\le p'$, $\cl(p)=p$ if $p\in\set{S}$;
		\item $\cl(p\join p')=\cl(p)\join\cl(p')$.
	\end{enumerate}
\end{lemma}
\begin{proof}
	Statement~(i)--(iv) can be verified directly by definition. We only show (v). Since $\cl(p)\join\cl(p')$ is an element of $\set{S}$ that dominates $p\join p'$, one has $\cl(p)\join\cl(p')\ge\cl(p\join p')$. On the other hand, we have
	$\cl(p\join p')$ dominates $\cl(p)$ and $\cl(p')$ by monotonicity, implying $\cl(p\join p')\ge\cl(p)\join\cl(p')$.  This finishes the proof.
\end{proof}
\begin{proof}[Proof of Proposition~\ref{prop:sfm}]
	Since 
	\begin{equation}\label{eq:inclusion}
		A\subseteq E(p(A))\subseteq E(\sigma^A),
	\end{equation} the definition
	\eqref{eq:G} and Lemma~\ref{lem:G-submodular}(iii) lead to
	\begin{equation}\label{eq:Gpen}
		G(A)=g(\sigma^A)+M\left|E(\sigma^A)\setminus A\right|,\qquad\forall A\subseteq E .
	\end{equation}
	To prove the submodularity of $G$, for any $A,B\subseteq E$, we need to estimate
	\begin{multline}\label{eq:G-submodularity}
		G(A)+G(B)-G(A\cup B)-G(A\cap B)\\
		=\underbrace{\left[g(\sigma^A)+g(\sigma^B)-g(\sigma^A\join\sigma^B)-g(\sigma^A\meet\sigma^B)\right]}_{:=\zeta_1}+\underbrace{\left[g(\sigma^A\meet\sigma^B)-g(\sigma^{A\cap B})+M\Gamma\right]}_{:=\zeta_2},
	\end{multline}
	where 
	\[	\Gamma:=\left|E(\sigma^A)\setminus A\right|+\left|E(\sigma^B)\setminus B\right|-\left|E(\sigma^A\join\sigma^B)\setminus(A\cup B)\right|
	-\left|E(\sigma^{A\cap B})\setminus(A\cap B)\right|.\] Since $g(\cdot)$ is submodular, one has $\zeta_1\ge0$. To prove that \eqref{eq:G-submodularity} is nonnegative, it remains to show $\zeta_2\ge0$.
	
	By Lemma~\ref{lem:G-submodular}(i),(iv) and (v), we have \[	\sigma^{A\cup B}=\cl\left(p(A\cup B)\right)=\cl(p(A))\join\cl(p(B))=\sigma^A\join\sigma^B\]
	and \[\sigma^{A\cap B}=\cl(p(A\cap B))\le\ \cl\bigl(p(A)\meet p(B)\bigr)\ \le\ \sigma^A\meet\sigma^B,\]
	where the last inequality holds because $\sigma^A\meet\sigma^B\in\set{S}$ dominates $p(A)\meet p(B)$. Moreover, using \eqref{eq:inclusion},
	$|A|+|B|=|A\cup B|+|A\cap B|$ and Lemma~\ref{lem:G-submodular}(ii), we obtain
	\begin{align*}
	\Gamma =\bigl|E(\sigma^A\meet\sigma^B)\bigr|-\bigl|E(\sigma^{A\cap B})\bigr|\ge 0,
	\end{align*}
	and $\Gamma=0$ if and only if $\sigma^{A\cap B}=\sigma^A\meet\sigma^B$ by Lemma~\ref{lem:G-submodular}(iii). Consequently, if $\Gamma=0$, one also has $\zeta_2=0$. If $\Gamma\ge1$, then one has 
	\[\zeta_2\ge M-\left[g(\sigma^{A\cap B})-g(\sigma^A\meet\sigma^B)\right]\ge0\]
	by the choice of $M$.  Hence, $G$ is submodular.
	
	For every $A\subseteq E$, \eqref{eq:Gpen} gives $G(A)\ge g(\sigma^A)\ge\min_{\sigma\in\set{S}}g(\sigma)$. Conversely, for
	$\sigma\in\set{S}$ and $A=E(\sigma)$, Lemma~\ref{lem:G-submodular}(iii) and (iv) imply $\sigma^A=\cl(p(A))=\cl(\sigma)=\sigma$ and thus
	$G(A)=g(\sigma)$. This proves part~(a). Part (b) can be seen from that every minimizer $A$ of $G$ satisfies
	$g(\sigma^A)\le G(A)=\min_{\sigma\in\set{S}}g(\sigma)$.
\end{proof}

\section{Exact solutions for rational data}\label{app:exact}

In this appendix, we prove Theorem~\ref{thm:exact-poly}, where Assumption~\ref{ass:normalization} is not in force. WLOG, we assume $Q$ and $q$ have integer entries for simplicity. The encoding size $L$ of $(Q,q)$ is the number of bits needed to represent the entries of $Q$ and $q$ in base 2, where an integer $r$ requires $1+\lceil \log_2(|r|+1)\rceil$ bits \cite[Section~1.3]{conforti2014integer}. For $\alpha\subseteq[n]$, we define $\Delta_\alpha:=\det(2Q_{\alpha\alpha})$, where $\Delta_\emptyset:=1$. We also define 
\[\bar{\Delta}:=\prod_{i\in[n]}\max\left\{1,\,2\sum_{j\in[n]}|Q_{ij}|\right\}.\]


\begin{lemma}\label{lem:denominators}
	Assume that $Q$ and $q$ are integral. If $x,x'\in[0,1]^n$  are basic solutions to \eqref{eq:zqp} such that $f(x)\neq f(x')$, then $|f(x)-f(x')|\ge1/(2\bar\Delta^2)$. 
\end{lemma}
\begin{proof}
	Let $\alpha=\alpha(x)$ and $\beta=\beta(x)$. By Hadamard's inequality for determinants, we have 
	\[  |\Delta_\alpha|\le\prod_{i\in\alpha}\norm{2}{2Q_{\alpha i}}\le \prod_{i\in\alpha}\norm{1}{2Q_{\alpha i}}\le\bar{\Delta},\]
	where $Q_{\alpha i}$ is the $i$-th column of $Q_{\alpha\alpha}$. By Cramer's rule, $\Delta_\alpha(2Q_{\alpha\alpha})^{-1}$ has integer entries. Since
	\begin{align*}
		f(x)=&x_{\alpha}^\top Q_{\alpha\alpha} x_\alpha+(q_{\alpha}+2Q_{\alpha\beta}\one)^\top x_{\alpha}+{\one}^\top Q_{\beta\beta}\one+q_{\beta}^\top\one\\
		=& -\frac{1}{2}(q_{\alpha}+2Q_{\alpha\beta}\one)^\top(2Q_{\alpha\alpha})^{-1}(q_{\alpha}+2Q_{\alpha\beta}\one)+{\one}^\top Q_{\beta\beta}\one+q_{\beta}^\top\one,
	\end{align*}
	one can deduce that $2\Delta_\alpha f(x)$ is an integer. Similarly,  $2\Delta_{\alpha'} f(x')$ is an integer, where $\alpha'=\alpha(x')$. Thus, there exists $k$ and $k'$ such that $f(x)=k/(2\Delta_\alpha)$ and $f(x')=k'/(2\Delta_{\alpha'})$. This implies
	\[ \left| f(x)-f(x') \right|=\frac{|k\Delta_{\alpha'}-k'\Delta_{\alpha}|}{2|\Delta_\alpha\Delta_{\alpha'}|}\ge\frac{1}{2|\Delta_\alpha\Delta_{\alpha'}|}\ge \frac{1}{2\bar{\Delta}^2}, \]
	where the first inequality is because the numerator is a nonzero integer.
\end{proof}
Algorithm~\ref{alg:convert} converts an arbitrary point of the box into a basic feasible solution to \eqref{eq:zqp} without increasing the objective value. In each pass, it moves the incumbent solution $x$ along a tangent direction $d$ that keeps the coordinates outside $\alpha(x)$ fixed and along which $f$ does not increase.

\begin{algorithm}[H]
	\caption{Conversion of a point $x\in[0,1]^n$ into a basic feasible solution }\label{alg:convert}
	\begin{algorithmic}[1]
		\Require a point $x\in[0,1]^n$
		\Ensure a basic solution $\tilde x$ of \eqref{eq:zqp} with $f(\tilde x)\le f(x)$
		\Loop
		\State $\alpha\gets\alpha(x)$, $g\gets\nabla f(x)$
		\If{$Q_{\alpha\alpha}$ is nonsingular}
		\If{$g_\alpha=0$}
		\State \Return $\tilde x\gets x$\label{ln:return}
		\EndIf
		\State $d_\alpha\gets-(2Q_{\alpha\alpha})^{-1}g_\alpha$\label{ln:newton}
		\Else
		\State choose $d_\alpha\neq0$ such that $Q_{\alpha\alpha}d_\alpha=0$\label{ln:null}
		\EndIf
		\State $d_{\alpha^c}\gets0$ and $d\gets-d$ if $g^\top d>0$\label{ln:sign}
		\State $\bar t\gets\max\{t\ge0:\ x+t d\in[0,1]^n\}$\label{ln:ratio} \Comment ratio test
		\If{$d^\top Qd>0$}
		\State $\bar t\gets\min\{\bar t,1\}$\label{ln:cap} 
		\EndIf
		\State $x\gets x+\bar t\,d$
		\EndLoop
	\end{algorithmic}
\end{algorithm}
\begin{proposition}\label{prop:convert}
	Algorithm~\ref{alg:convert}  returns a basic solution $\tilde x$ to \eqref{eq:zqp} satisfying $f(\tilde x)\le f(x)$ in $\bigO{n^4}$ time.
\end{proposition}
\begin{proof}
	The algorithm terminates only if $Q_{\alpha\alpha}$ is nonsingular and $[\nabla f(x)]_{\alpha}=0$ for $\alpha=\alpha(x)$, i.e., only if $x$ is a basic solution. In each iteration that does not return the solution, the moving direction is either the Newton direction if $Q_{\alpha\alpha}$ is nonsingular or a direction in the null space of $Q_{\alpha\alpha}$ otherwise. By Line~\ref{ln:newton} and \ref{ln:sign}, both choices are decreasing directions of the objective. Thus, the objective value does not increase throughout the process. Moreover, by the ratio test in Line~\ref{ln:ratio} and Line~\ref{ln:cap}, the number of fractional coordinates of $x$ decreases in every iteration, except possibly in the last two. Hence, the algorithm can terminate in at most $n+2$ steps. Because each iteration requires $\bigO{n^3}$ arithmetic operations to solve the system of linear equations with $Q_{\alpha\alpha}$, one obtains the complexity bound $\bigO{n^4}$.
\end{proof}

\begin{lemma}\label{lem:exact}
	Assume that $Q$ and $q$ have integer entries. If a point
	$\hat x\in[0,1]^n$ satisfies $f(\hat x)<f^*+1/(2\bar\Delta^2)$, then applying Algorithm~\ref{alg:convert} to $\hat x$ yields an
	optimal solution to \eqref{eq:zqp}.
\end{lemma}
\begin{proof}
	Let $\tilde{x}$ be the solution produced by Algorithm~\ref{alg:convert} for $\hat{x}$. Then $\tilde{x}$ is a basic solution by Proposition~\ref{prop:convert}. Let $x^*$ be any optimal basic solution to \eqref{eq:zqp}. Then
	\[ f(x^*)=f^*\le f(\tilde{x})\le f(\hat{x})< f(x^*) +\frac{1}{2\bar{\Delta}^2}.\]
	Therefore,  $f(\tilde{x})=f(x^*)=f^*$ by Lemma~\ref{lem:denominators}.
\end{proof}
\begin{proof}[Proof of Theorem~\ref{thm:exact-poly}]
	Since $\max\{1,\sum_{j\in[n]}|Q_{ij}|\}\le\prod_{j\in[n]}(1+|Q_{ij}|)$ for all $i\in[n]$, we can estimate the encoding size of $\bar{\Delta}$ and $\norm{\infty}{Q}$ by
	\[	\log_2(\bar\Delta)\le n+\sum_{i,j\in[n]}\log_2\left(1+|Q_{ij}|\right) \le L\]
	and 
	\[ \log_2(\|Q\|_\infty)\le \sum_{i,j\in[n]}\log_2\left(1+|Q_{ij}|\right) \le L. \]
	Let $\epsilon:=1/(4\bar\Delta^2\|Q\|_\infty)\in(0,1/2)$. Then the encoding size of $n/\epsilon$ satisfies
	\[
	\log_2\frac n\epsilon=2+\log_2n+2\log_2\bar\Delta+\log_2\|Q\|_\infty\le2+\log_2n+3L=\bigO{L}.
	\]
	By Theorem~\ref{thm:main}, a point $\hat x\in[0,1]^n$ satisfying
	$f(\hat x)\le f^*+\epsilon\,\|Q\|_\infty<f^*+1/(2\bar\Delta^2)$ can be computed in $\bigO{(n^{29/2}L^8}$ time. By
	Lemma~\ref{lem:exact} and Proposition~\ref{prop:convert}, such $\hat x$ can be further converted into an optimal basic
	solution of \eqref{eq:zqp} in $\bigO{n^4}$ time.  This finishes the proof.
\end{proof}

\end{document}